\documentclass[11pt]{article}

\usepackage[a4paper,hmargin=21mm,vmargin=19mm,footskip=10mm]{geometry}
\usepackage[T1]{fontenc}
\usepackage[utf8]{inputenc}
\usepackage{lmodern}

\usepackage{amsmath, amsthm, amssymb, amsfonts, mathtools}
\numberwithin{equation}{section}

\usepackage{graphicx,microtype,placeins}
\usepackage{enumitem}
\setlist[itemize,enumerate]{leftmargin=1.5em,topsep=4pt plus 1pt,itemsep=3pt plus 1pt,parsep=0pt,partopsep=0pt}

\usepackage{xcolor}

\usepackage{hyperref}
\hypersetup{
  colorlinks=true,
  linkcolor=blue!60!black,
  citecolor=blue!60!black,
  urlcolor=blue!60!black
}

\usepackage{titlesec}
\titleformat{\section}{\normalfont\Large\bfseries}{\thesection}{0.8em}{}
\titleformat{\subsection}{\normalfont\large\bfseries}{\thesubsection}{0.8em}{}
\titleformat{\subsubsection}{\normalfont\normalsize\bfseries}{\thesubsubsection}{0.6em}{}
\titlespacing*{\section}{0pt}{1.2ex plus .2ex}{0.8ex}
\titlespacing*{\subsection}{0pt}{1.0ex plus .2ex}{0.6ex}
\titlespacing*{\subsubsection}{0pt}{0.8ex plus .2ex}{0.4ex}

\titlespacing*{\paragraph}{0pt}{1.2ex plus .2ex}{.6em}
\titleformat{\paragraph}[runin]{\normalfont\normalsize\bfseries}{}{0pt}{}[.]

\newtheorem{theorem}{Theorem}[section]
\newtheorem{lemma}[theorem]{Lemma}
\newtheorem{corollary}[theorem]{Corollary}
\theoremstyle{definition}
\newtheorem{definition}[theorem]{Definition}
\newtheorem{assumption}[theorem]{Assumption}
\newtheorem{remark}[theorem]{Remark}

\newcommand{\R}{\mathbb{R}}
\newcommand{\E}{\mathbb{E}}
\newcommand{\D}{\mathcal{D}}
\newcommand{\norm}[1]{\left\lVert#1\right\rVert}
\newcommand{\inner}[2]{\langle#1,#2\rangle}
\allowdisplaybreaks[2]

\title{A Near Optimal Stepsize Schedule for Stochastic Gradient Method in Smooth Convex Optimization}
\author{Luwei Bai\thanks{School of Computing and Augmented Intelligence, Arizona State University, Tempe, AZ, USA (\href{mailto:luweibai@asu.edu}{\texttt{luweibai@asu.edu}}, \href{mailto:baoyu.zhou@asu.edu}{\texttt{baoyu.zhou@asu.edu}}).} \and Baoyu Zhou\footnotemark[1]}
\date{}
\hypersetup{pdftitle={A Near Optimal Stepsize Schedule for Stochastic Gradient Method in Smooth Convex Optimization},pdfauthor={Luwei Bai and Baoyu Zhou}}

\begin{document}
\maketitle

\begin{abstract}
We determine how much stepsize design can reduce the iteration complexity of the stochastic gradient method when performance is measured at the last iterate. We consider convex functions with $L$-Lipschitz gradients, an initial point within distance $R$ of a minimizer, and conditionally unbiased stochastic gradients with conditional variance at most $\sigma^2$. We prove a lower bound on the iteration complexity of all nonnegative predetermined schedules and construct a schedule that matches it up to a universal constant factor. Our schedule may use stepsizes larger than $\tfrac{2}{L}$ in the early iterations, followed by decreasing stepsizes in $[0,\tfrac{2}{L}]$. For $\epsilon\in(0,\tfrac{LR^2}{4}]$, our schedule achieves the order-optimal iteration complexity in the worst case over all dimensions, i.e., $\Theta\!\left(
 \left(\frac{LR^2}{\epsilon}\right)^\rho
 +\left(\frac{LR^2}{\epsilon}\right)^\rho
  \left(\frac{R\sigma}{\epsilon}\right)^{2(1-\rho)}
 +\left(\frac{R\sigma}{\epsilon}\right)^2
 \right)$ with $\rho=\log_{1+\sqrt{2}}2$.
% \begin{equation*}
%  \Theta\!\left(
%  \left(\frac{LR^2}{\epsilon}\right)^\rho
%  +\left(\frac{LR^2}{\epsilon}\right)^\rho
%   \left(\frac{R\sigma}{\epsilon}\right)^{2(1-\rho)}
%  +\left(\frac{R\sigma}{\epsilon}\right)^2
%  \right),
%  \qquad \rho=\log_{1+\sqrt{2}}2.
% \end{equation*}
For any prescribed number of iterations $N$ satisfying $(\tfrac{LR}{\sigma})^2\in[0,\tfrac{29N}{7}]$, our schedule uniquely minimizes the worst-case terminal error over all nonnegative predetermined schedules in every fixed dimension.
\end{abstract}

\section{Introduction}

Consider the optimization problem
\begin{equation*}
  \min_{x\in\R^d} f(x),
\end{equation*}
where $d\in\mathbb N$ and $f:\R^d\to\R$ is differentiable, convex, and $L$-smooth for some $L\in\R_{>0}$. Thus, for every $(x,y)\in\R^d\times\R^d$,
\begin{equation*}
  f(y)\ge f(x)+\inner{\nabla f(x)}{y-x}\quad\text{and}\quad \norm{\nabla f(y)-\nabla f(x)}\le L\norm{y-x}.
\end{equation*}
We denote this class of objective functions by $\mathcal F_{0,L}(\R^d)$. We further assume that $f$ attains its minimum at some $x_\star \in \R^d$ and denote the optimal function value by $f_\star := f(x_\star)$. Given a fixed iteration horizon $N \in \mathbb N$ and an initial radius $R \in \R_{\ge 0}$, starting from an initial point $x_0 \in \R^d$ satisfying $\norm{x_0 - x_\star}\in[0,R]$, the stochastic gradient (SG) method queries a stochastic gradient oracle at each iterate. We assume that the oracle satisfies the following assumption.

\begin{assumption}[Stochastic oracle]\label{ass:oracle}
Let $\mathcal H_k$ be the $\boldsymbol{\sigma}$-algebra generated by the initial point and the first $k$ oracle outputs. Specifically,
\begin{equation*}
  \mathcal H_0:=\boldsymbol{\sigma}(x_0)\quad\text{and}\quad \mathcal H_k:=\boldsymbol{\sigma}(x_0,g_0,\ldots,g_{k-1})\quad\forall k\in\{1,\ldots,N\}.
\end{equation*}
For each $k \in \{0, 1, \ldots, N-1\}$, the query point $x_k$ is $\mathcal H_k$-measurable, and the oracle returns a random vector $g_k \in \R^d$ satisfying
\begin{equation}\label{eq:unbiasedness}
  \mathbb E[g_k\mid\mathcal H_k]=\nabla f(x_k)\quad\text{and}\quad \mathbb E[\norm{g_k-\nabla f(x_k)}^2\mid\mathcal H_k]\le\sigma^2
\end{equation}
almost surely, where $\sigma>0$ is a constant parameter.
\end{assumption}
Throughout the paper, we write $\E_k[\cdot]:=\mathbb E[\cdot\mid\mathcal H_k]$ and omit the subscript when conditioning on the initial history, i.e., $\E[\cdot]:=\mathbb E[\cdot\mid\mathcal H_0]$.
We express stepsizes in units of $\tfrac{1}{L}$. 
Before the first oracle call, we choose the normalized schedule $h=(h_0,\ldots,h_{N-1})\in\R_{\ge0}^N$ as a function of $(N,L,R,\sigma)$. Then the SG method makes iterative updates
\begin{equation}\label{eq:sgd}
  x_{k+1}=x_k-\frac{h_k}{L}g_k\quad\forall k\in\{0,\ldots,N-1\}.
\end{equation}
We call a stepsize \emph{large} if $h_k\in(2,\infty)$ and \emph{short} otherwise. We measure performance by the expected function error $\E[f(x_N)-f_\star]$ at the last iterate $x_N$ and define the initial signal by
\begin{equation}\label{eq:normal}
  \gamma_0:=\left(\frac{LR}{\sigma}\right)^2.
\end{equation}
An early analysis of the SG method established $\E[f(x_N)-f_\star]=O(N^{-1/3})$ for stepsizes proportional to $(k+1)^{-2/3}$ when the sample losses are almost surely convex and $L$-smooth~\cite[Theorem~4]{moulines2011nonasymptotic}. On bounded convex domains with uniformly bounded stochastic gradients, the projected SG method attains an $O(N^{-1/2})$ bound on the expected last-iterate error with a piecewise constant stepsize~\cite{jain2019making}.
Under Assumption~\ref{ass:oracle}, the SG method with constant stepsize $h_k=h_0=\min\{\tfrac12,\tfrac{LR}{\sigma\sqrt N}\}$ yields $\E[f(\bar x_N)-f_\star]=O(\tfrac{LR^2}{N}+\tfrac{R\sigma}{\sqrt N})$ for the average iterate $\bar x_N:=\tfrac1N\sum_{k=0}^{N-1}x_k$~\cite{stich2019unified}.
For a prescribed horizon $N$, the linearly decreasing stepsizes $h_k=(1-\tfrac{k}{N})h_0$ yield the same bound up to constants at the last iterate $x_N$~\cite[Theorem~3.4]{liu2023revisiting}.
For a given stepsize rule, let $N_\epsilon$ denote the least iteration horizon that guarantees $\E[f(x_N)-f_\star]\le\epsilon$ on every admissible instance. For the linearly decreasing stepsize rule and $\epsilon\in(0,\tfrac{LR^2}{4}]$, we have
\begin{equation}
\label{eq:classical}
  \E[f(x_N)-f_\star]=O\!\left(\frac{LR^2}{N}+\frac{R\sigma}{\sqrt N}\right) \quad\text{and}\quad N_\epsilon=O\!\left(\frac{LR^2}{\epsilon}+\left(\frac{R\sigma}{\epsilon}\right)^2\right).
\end{equation}
% The dependence on $\tfrac{R\sigma}{\sqrt{N}}$ in~\eqref{eq:classical} is optimal in order. 
We have already known from~\cite{woodworth2021minmax} that a one-dimensional smooth convex quadratic function with additive Gaussian noise forces the worst-case expected error of the order at least $\min\{LR^2,\tfrac{R\sigma}{\sqrt N}\}$, so the SG method requires $\Omega((\tfrac{R\sigma}{\epsilon})^2)$ iterations once $\epsilon$ is sufficiently small relative to $LR^2$.
The remaining question is therefore whether predetermined stepsizes can reduce the dependence on $\tfrac{LR^2}{\epsilon}$ in~\eqref{eq:classical} while retaining the order $\bigl(\tfrac{R\sigma}{\epsilon}\bigr)^2$.
% In fact, the dependence on the initial distance has also been studied in~\cite{cortild2025bias}, which sharpens the coefficient of $R^2$ in bounds on $\tfrac1N\sum_{k=0}^{N-1}\E[f(x_k)-f_\star]$ for constant stepsizes $h_k=h_0$. When $f$ is an expectation of $L$-smooth convex functions and $h_0\in(0,2)\setminus\{1\}$, this coefficient matches the worst-case coefficient for deterministic gradient descent with the same stepsizes. For fixed $h_0\in(0,2)$, however, the dependence on the initial distance remains of order $\tfrac{LR^2}{N}$.
The work in~\cite{cortild2025bias} also focuses on improving the \(\tfrac{LR^2}{\epsilon}\) term in iteration complexity bounds for the SG method. For convex, \(L\)-smooth sample losses with gradient variance at most \(\sigma^2\) at a minimizer, choosing constant stepsize \(h_k=h_0\in(0,1)\) yields a bound on \(\tfrac1N\sum_{k=0}^{N-1}\mathbb E[f(x_k)-f_\star]\) whose first term matches the worst-case convergence rate of deterministic gradient descent with the same stepsize, including the exact constant, and whose second term has the optimal order \(\tfrac{R\sigma}{\sqrt N}\).

% Short stepsizes alone cannot achieve this improvement. For every $h\in[0,\tfrac{3}{2}]^N$, the exact worst-case terminal error in~\cite[Theorem~1.1]{grimmer2026exact} is attained in dimension $N+1$. For $\gamma_0\in[0,\tfrac{3\sqrt{3}}{2}\sqrt N]$, minimizing this error over $[0,\tfrac{3}{2}]^N$ yields the unique global minimizer over all nonnegative predetermined schedules~\cite{grimmer2026exact}. The worst-case error is at least $\tfrac{LR^2}{2(1+2\sum_{k=0}^{N-1}h_k)}$, which is at least $\tfrac{LR^2}{2(1+3N)}$ throughout $[0,\tfrac{3}{2}]^N$ and thus still requires $\Omega(\tfrac{LR^2}{\epsilon})$ iterations. As we show in Section~\ref{sec:lower}, the optimal iteration complexity over all schedules $h\in[0,2]^N$ remains $\Theta\!\left(\tfrac{LR^2}{\epsilon}+\left(\tfrac{R\sigma}{\epsilon}\right)^2\right)$. Therefore, no schedule $h\in[0,2]^N$ can reduce the order of $\tfrac{LR^2}{\epsilon}$ in~\eqref{eq:classical}.
Short stepsizes alone cannot improve the order of the $\tfrac{LR^2}{\epsilon}$ term in~\eqref{eq:classical}. The exact worst-case error formula in~\cite{grimmer2026exact} implies that the optimal iteration complexity over $h\in[0,\tfrac32]^N$ is $\Theta\!\left(\tfrac{LR^2}{\epsilon}+\left(\tfrac{R\sigma}{\epsilon}\right)^2\right)$. In Section~\ref{sec:lower}, we will show that the same order remains optimal over the larger class $h\in[0,2]^N$. Therefore, no schedule $h\in[0,2]^N$ can reduce the order of $\tfrac{LR^2}{\epsilon}$ in~\eqref{eq:classical}.

In the deterministic setting, large stepsizes already yield an order improvement in iteration complexity. The silver stepsize schedule was firstly introduced in~\cite{altschuler2025multistep} for smooth strongly convex optimization. For smooth convex objectives, gradient descent with the constant stepsize $h_k=1$ requires $\Theta(\tfrac{LR^2}{\epsilon})$ iterations to guarantee $f(x_N)-f_\star\le\epsilon$. By using large stepsizes, the silver stepsize schedule achieves the same accuracy in $O\bigl((\tfrac{LR^2}{\epsilon})^\rho\bigr)$ iterations for horizons of the form $N=2^j-1$ with $j\in\mathbb N$~\cite{altschuler2024silver}, where
\begin{equation}
\label{eq:silver}
  \rho:=\log_{1+\sqrt{2}}2\approx 0.78644.
\end{equation}
Composition rules extend the construction to every prescribed horizon and retain the $O\bigl((\tfrac{LR^2}{\epsilon})^\rho\bigr)$ iteration bound~\cite{grimmer2024composing,zhang2026accelerated}. A matching lower bound makes $\Theta\bigl((\tfrac{LR^2}{\epsilon})^\rho\bigr)$ the optimal fixed-horizon iteration complexity over all predetermined real stepsize sequences~\cite{jeong2026silver}. A single schedule chosen independently of the horizon guarantees the target accuracy at every iterate from $O\bigl((\tfrac{LR^2}{\epsilon})^{\frac{1+\rho}{2}}\bigr)$ iterations onward~\cite{zhang2025anytime}. For such horizon-independent schedules, the exponent $\tfrac{1+\rho}{2}\approx 0.89322$ is optimal up to subpolynomial factors for predetermined nonnegative stepsizes~\cite{ye2026silver}.

Large stepsizes also benefit the SG method in several settings. For smooth $\mu$-strongly convex objectives with finite-support gradient noise, a two-step schedule improves the squared-distance guarantee of the constant stepsize $h_k=\tfrac{2L}{L+\mu}$ at sufficiently low noise by taking a second step $h_1>2$~\cite{bai2025generalization}. Subsequent work constructs a predetermined schedule for arbitrary horizons $N\in\mathbb N$ under the general unbiased, bounded-variance oracle setting rather than finite-support noise~\cite{bai2026accelerating}. When $\tfrac{R}{\sigma}$ is sufficiently small, this schedule consists solely of constant and diminishing short stepsizes that match the optimal short-step schedule; otherwise, it begins with large stepsizes, achieving a strictly better squared-distance guarantee. For linearly separable classification with cross-entropy loss in linear classifiers and a class of two-layer neural networks, where the conditional minibatch gradient variance vanishes with the training loss, a large horizon-dependent constant stepsize improves convergence to achieve last-iterate training loss at most $\epsilon$ within $O(\epsilon^{-\frac{1}{2}})$ iterations with high probability~\cite{emmanouilidis2026sgd}.

Together, these results show that large stepsizes yield an order improvement in deterministic gradient descent and also benefit the SG method in strongly convex and vanishing-noise settings. For general smooth convex objectives under Assumption~\ref{ass:oracle}, gradient noise may persist even at a minimizer, so the large stepsizes required to improve the dependence on $\tfrac{LR^2}{\epsilon}$ also amplify the noise injected at each oracle call. This trade-off motivates the central question of this paper:
\begin{quote}
\emph{How much can predetermined stepsize design improve the iteration complexity of the last-iterate SG method under Assumption~\ref{ass:oracle}, and what large-stepsize schedule achieves this improvement?}
\end{quote}

We fix an iteration horizon $N\in\mathbb N$ and a stepsize schedule $h\in\R_{\ge0}^N$. Let $\mathfrak O_\sigma(f)$ denote the oracles satisfying Assumption~\ref{ass:oracle}, and let $\E_{\mathcal O}[\cdot]$ denote expectation conditional on $x_0$ under oracle $\mathcal O$. With $x_N$ generated by~\eqref{eq:sgd}, we define the worst-case terminal error in dimension $d\in\mathbb N$ and over all dimensions, respectively, by
\begin{equation}\label{eq:risk}
  \D_{N,d}(h):=\sup_{\substack{f\in\mathcal F_{0,L}(\R^d),\ x_\star\in\arg\min f(x)\\ x_0\in\R^d,\ \norm{x_0-x_\star}\in[0,R]\\ \mathcal O\in\mathfrak O_\sigma(f)}}\E_{\mathcal O}[f(x_N)-f(x_\star)]
  \quad \text{and} \quad \D_N(h):=\sup_{d\in\mathbb N}\D_{N,d}(h).
\end{equation}
The main purpose of this paper is to study the stepsize design problem
\begin{equation}\label{eq:stepsize-design}
  \inf_{h\in\R_{\ge0}^N}\D_N(h).
\end{equation}

\begin{figure}[!htbp]
  \centering
  \includegraphics[width=0.8\linewidth]{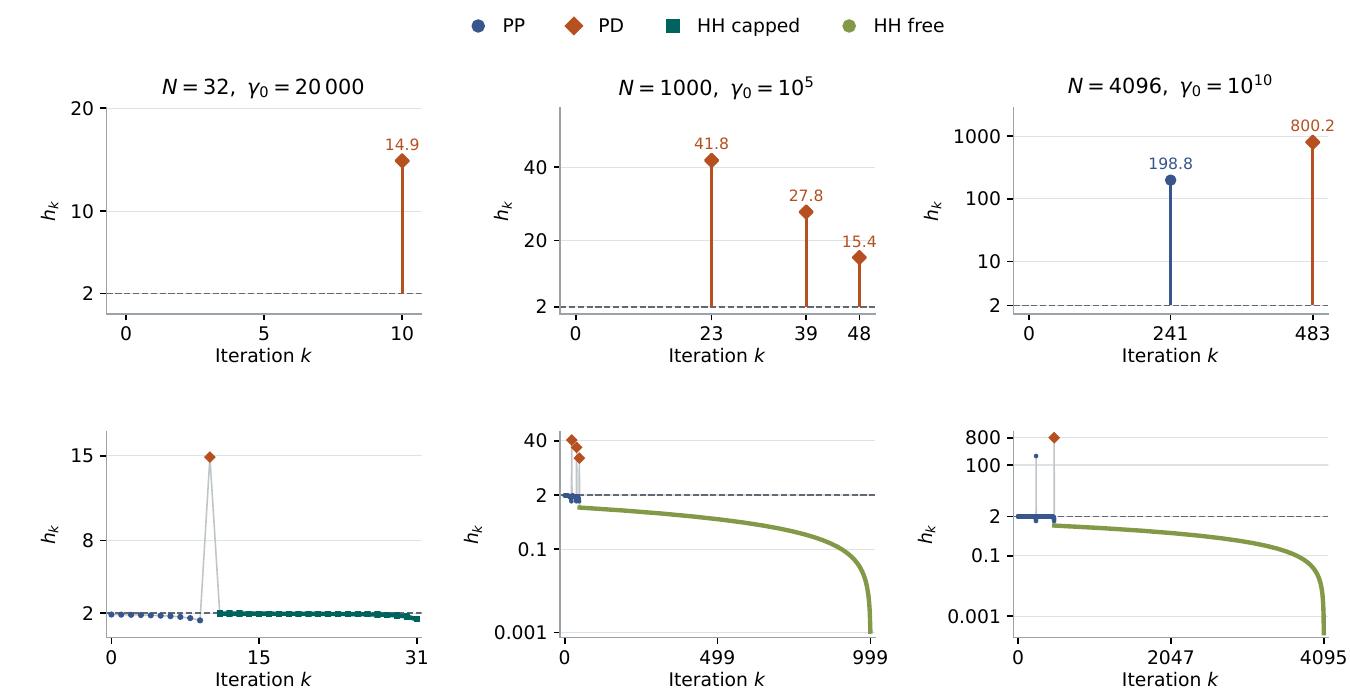}
  \caption{Normalized stepsizes satisfying $h_k>2$ (top) and the complete schedules (bottom).}
  \label{fig:large}
\end{figure}

\begin{figure}[!htbp]
  \centering
  \includegraphics[width=0.8\linewidth]{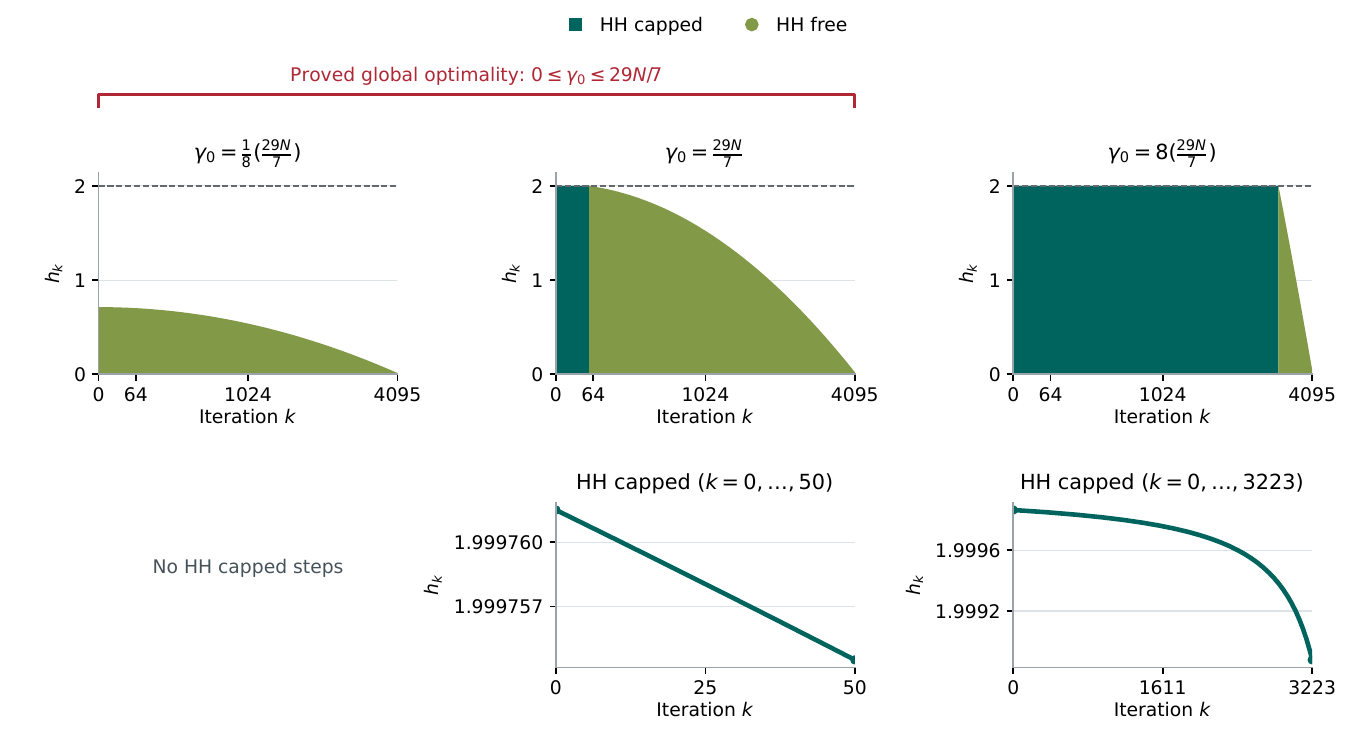}
  \caption{Pure HH schedules at $N=4096$ in the top row and enlarged views of their capped prefixes in the bottom row.}
  \label{fig:hh}
\end{figure}

Our main contributions are as follows.
\begin{itemize}
\item First of all, we prove a lower bound on the iteration complexity of any predetermined stepsize schedule. For $\epsilon\in(0,\tfrac{LR^2}{4}]$, we demonstrate in Theorem~\ref{thm:lower} that guaranteeing $\D_N(h)\le\epsilon$ requires an iteration horizon to be at least
\begin{equation*}
  N=\Omega\!\left(\left(\frac{LR^2}{\epsilon}\right)^\rho+\left(\frac{LR^2}{\epsilon}\right)^\rho\left(\frac{R\sigma}{\epsilon}\right)^{2(1-\rho)}+\left(\frac{R\sigma}{\epsilon}\right)^2\right),
\end{equation*}
where $\rho$ is given by~\eqref{eq:silver}. The factor $\bigl(\tfrac{LR^2}{\epsilon}\bigr)^\rho$ matches the optimal iteration complexity of deterministic gradient descent. Such lower bound of iteration horizon also includes $\bigl(\tfrac{R\sigma}{\epsilon}\bigr)^2$ from~\eqref{eq:classical}. Meanwhile, the product of $\bigl(\tfrac{LR^2}{\epsilon}\bigr)^\rho$ and $\bigl(\tfrac{R\sigma}{\epsilon}\bigr)^{2(1-\rho)}$ quantifies the cost of amplifying noise when taking large steps.

\item Moreover, we construct a predetermined stepsize schedule whose iteration complexity matches the lower bound in Theorem~\ref{thm:lower} up to a universal constant factor. Our construction combines the primitive--primitive (PP) and primitive--dominant (PD) joins from large-stepsize schedule design for deterministic gradient descent~\cite{zhang2026accelerated} with a Huber-to-Huber (HH) rule that prepends a short step. We bound the accumulated noise under these three rules in Theorem~\ref{thm:cert}, and establish the matching upper bound on $N_\epsilon$ in Theorem~\ref{thm:upper}.

\item Lastly, for every fixed dimension $d\in\mathbb N$ and every $\gamma_0\in[0,\tfrac{29N}{7}]$, we demonstrate that our schedule uniquely minimizes $\D_{N,d}$ over all nonnegative predetermined schedules (see Theorem~\ref{thm:exact}). A one-dimensional instance construction removes the dimension restriction in~\cite{grimmer2026exact}, and allowing normalized stepsizes above $\tfrac32$ enlarges the range of $\gamma_0$.
\end{itemize}
We show in Figures~\ref{fig:large} and~\ref{fig:hh} how the normalized stepsizes $h_k$ vary with the iteration index $k$ for different horizons $N$ and initial signals $\gamma_0$.

Figure~\ref{fig:large} shows schedules with one or more blocks of PP steps, each ending in a PD step, followed by an HH suffix. In each block shown, the largest step is the PD step. These peaks decrease across the three blocks in the middle column. In the right column, the single PD step reaches $h_{483}\approx800$.

For sufficiently small $\gamma_0$, the schedule consists entirely of HH steps. In Figure~\ref{fig:hh}, the \emph{HH capped} steps, when present, decrease slowly just below $2$, whereas the \emph{HH free} steps decrease much faster toward zero.

The red bracket in Figure~\ref{fig:hh} marks the proved global-optimality region $\gamma_0\in[0,\tfrac{29N}{7}]$ covering the first two columns, so both complete schedules are globally optimal over all nonnegative predetermined stepsizes. The nontrivial capped prefix in the middle column demonstrates that the HH capped phase is necessary, and simply holding those steps flat at two cannot preserve global optimality.

\FloatBarrier
\subsection{Notation}\label{sec:notation}
We write $\mathbb N:=\{1,2,\ldots\}$ and $\mathbb N_0:=\mathbb N\cup\{0\}$. For $d\in\mathbb N$, $\R^d$ denotes $d$-dimensional Euclidean space equipped with the standard inner product $\langle\cdot,\cdot\rangle$ and Euclidean norm $\|\cdot\|$. For $a\in\R$ and $\diamond\in\{<,\le,>,\ge\}$, we set $\R_{\diamond a}:=\{x\in\R:x\diamond a\}$ and write $\R_{\diamond a}^d$ for the set of vectors in $\R^d$ whose coordinates all lie in $\R_{\diamond a}$. For $(i,j)\in\mathbb Z^2$, the index set $\{i,\ldots,j\}$ is empty whenever $j\in(-\infty,i)$, and empty sums and products equal $0$ and $1$, respectively.

An ordered list $a$ of length $|a|=m\in\mathbb N$ is indexed from $0$ to $m-1$ as $a=(a_0,\ldots,a_{m-1})$, while $\emptyset$ denotes the empty list with $|\emptyset|=0$. We write $(a_k)_{k=i}^j:=(a_i,\ldots,a_j)$, with $(a_k)_{k=i}^j=\emptyset$ if the index set is empty. Given two lists $a=(a_0,\ldots,a_{m-1})$ and $b=(b_0,\ldots,b_{n-1})$, their concatenation has length $m+n$ and is defined by $a\mathbin\|b:=(a_0,\ldots,a_{m-1},b_0,\ldots,b_{n-1})$. In particular, $a\mathbin\|\emptyset=\emptyset\mathbin\|a=a$. We write $(x)_+:=\max\{x,0\}$ for the positive part of $x\in\R$, $\mathbf 1\{E\}$ for the indicator of a condition $E$, and $\#\{\cdot\}$ for the cardinality of a finite set. Unless a base is specified, $\log$ denotes the natural logarithm. The asymptotic symbols $O$, $\Omega$, and $\Theta$ hide only universal constants independent of the problem parameters unless explicitly stated otherwise.

\section{Lower Bound for Predetermined Stepsize Schedules}\label{sec:lower}

Fix $(L,R,\sigma,\epsilon)\in\R_{>0}\times\R_{\ge0}\times\R_{>0}\times\R_{>0}$. Using $\D_N(h)$ from~\eqref{eq:risk}, we define the optimal iteration complexity over all nonnegative predetermined schedules by
\begin{equation}
\label{eq:optimal-calls}
  N_\epsilon^{\mathrm{opt}}:=\min\bigl\{N\in\mathbb N:\ \exists\,h\in\R_{\ge0}^N\text{ with }\D_N(h)\le\epsilon\bigr\}.
\end{equation}
The schedule $h$ may depend on $(N,L,R,\sigma,\epsilon)$ and must guarantee the target accuracy on every admissible instance in~\eqref{eq:risk}. Our goal in this section is to establish a lower bound on $N_\epsilon^{\mathrm{opt}}$. Define
\begin{equation}\label{eq:suffix}
  D_i:=1+2\sum_{j=i}^{N-1}h_j\quad\forall i\in\{0,\ldots,N-1\}\quad\text{and}\quad D_N:=1.
\end{equation}

We first use Huber functions to bound $\D_N(h)$ from below for any fixed schedule $h$.

\begin{lemma}[Lower bound via Huber functions]\label{lem:huber}
For every $N\in\mathbb N$ and $h\in\R_{\ge0}^N$, it holds that
\begin{equation}\label{eq:huber}
 \frac{2L}{\sigma^2}\D_N(h)
 \ge \frac{\gamma_0}{D_0}+\sum_{i=0}^{N-1}\frac{h_i^2}{D_{i+1}}.
\end{equation}
There exist $f\in\mathcal F_{0,L}(\R^{N+1})$, $x_\star\in\arg\min_{x\in\R^{N+1}} f(x)$, $x_0\in\R^{N+1}$ with $\norm{x_0-x_\star}=R$, and an oracle $\mathcal O$ satisfying Assumption~\ref{ass:oracle} such that the iterate $x_N$ generated by~\eqref{eq:sgd} satisfies
$\tfrac{2L}{\sigma^2}\E_{\mathcal O}[f(x_N)-f_\star]=\tfrac{\gamma_0}{D_0}+\sum_{i=0}^{N-1}\tfrac{h_i^2}{D_{i+1}}$.
% There is an admissible instance on $\R^{N+1}$ for which $\tfrac{2L}{\sigma^2}\E[f(x_N)-f_\star]$ equals the right-hand side of~\eqref{eq:huber}.
\end{lemma}

\begin{proof}
We use the construction in~\cite{grimmer2026exact}. For parameter $\delta\geq 0$, let's define
\begin{equation}\label{eq:huber-function}
 H_\delta(z)=
 \begin{cases}
 \tfrac{z^2}{2},& \text{if } z\in[-\delta,\delta],\\
 \delta |z|-\tfrac{\delta^2}{2},& \text{if } z\in\R\setminus[-\delta,\delta].
 \end{cases}
\end{equation}
We write $x=(x^{(0)},\ldots,x^{(N)})\in\R^{N+1}$. For each $k\in\{0,\ldots,N\}$, let's define $e_k\in\R^{N+1}$ by $e_k^{(k)}=1$ and $e_k^{(i)}=0$ for all $i\in\{0,\ldots,N\}\setminus\{k\}$.
Take $x_\star=0$, $x_0=R e_0$, and add independent noise $\pm\sigma e_{k+1}$ with equal probabilities at oracle call $k$.
 We set $b_0=R$, $b_i=\tfrac{h_{i-1}\sigma}{L}$ for $i\in\{1,\ldots,N\}$, and $\delta_i=\tfrac{b_i}{D_i}$ for $i\in\{0,\ldots,N\}$. The objective $f(x)=L\sum_{i=0}^N H_{\delta_i}(x^{(i)})$ is convex and $L$-smooth, with $x^{(i)}$ denoting the element corresponding to the $i$th coordinate.

With fixed $i\in\{0,\ldots,N\}$, by construction, it holds that $|x_i^{(i)}|=b_i$ and subsequent oracle calls add no noise to coordinate $i$. By~\eqref{eq:huber-function}, $H_{\delta_i}'(z)=\delta_i\operatorname{sign}(z)$ for $z\in\R\setminus(-\delta_i,\delta_i)$. Thus~\eqref{eq:sgd} and~\eqref{eq:suffix} give, by induction on $k\in\{i,\ldots,N\}$,
\begin{equation}\label{eq:huber-iterate}
 |x_k^{(i)}|=b_i-\delta_i\sum_{j=i}^{k-1}h_j
 \ge b_i-\delta_i\sum_{j=i}^{N-1}h_j
 =\frac{b_i+\delta_i}{2}\ge\delta_i.
\end{equation}
By~\eqref{eq:huber-function} and~\eqref{eq:huber-iterate} at $k=N$, $H_{\delta_i}(x_N^{(i)})=\tfrac{\delta_i b_i}{2}=\tfrac{b_i^2}{2D_i}$ for every realization of the noise. Summing over the coordinates and taking expectations yields
\begin{equation*}
 \E[f(x_N)-f_\star]
 =\frac{L}{2}\sum_{i=0}^N\frac{b_i^2}{D_i}
 =\frac{LR^2}{2D_0}+\frac{\sigma^2}{2L}\sum_{i=0}^{N-1}\frac{h_i^2}{D_{i+1}},
\end{equation*}
which concludes the statement.
\end{proof}

Building on Lemma~\ref{lem:huber}, the following theorem gives a lower bound on the optimal iteration complexity $N_\epsilon^{\mathrm{opt}}$ defined in~\eqref{eq:optimal-calls}.

\begin{theorem}[Three-term lower bound]\label{thm:lower}
Under Assumption~\ref{ass:oracle}, for every $\epsilon\in(0,\tfrac{LR^2}{4}]$, we have
\begin{equation}
\label{eq:lower}
  N_\epsilon^{\mathrm{opt}}=\Omega\!\left(\left(\frac{LR^2}{\epsilon}\right)^\rho+\left(\frac{LR^2}{\epsilon}\right)^\rho\left(\frac{R\sigma}{\epsilon}\right)^{2(1-\rho)}+\left(\frac{R\sigma}{\epsilon}\right)^2\right),
\end{equation}
where $\rho$ is defined in~\eqref{eq:silver}.
\end{theorem}

\begin{proof}
We consider a fixed schedule $h\in\R_{\ge0}^N$ satisfying $\D_N(h)\le\epsilon$. By~\eqref{eq:suffix} and~\eqref{eq:huber}, we have that
\begin{equation}\label{eq:lower-moments}
 D_0\ge\frac{LR^2}{2\epsilon}\ge2,\qquad
 \sum_{i=0}^{N-1}h_i\ge\frac{D_0}{4},\qquad \text{and} \qquad
 \sum_{i=0}^{N-1}h_i^2\le\frac{2L\epsilon}{\sigma^2}D_0.
\end{equation}
It follows the Cauchy--Schwarz inequality and~\eqref{eq:lower-moments} that
\begin{equation}\label{eq:lower-third}
 N\ge\frac{(\sum_{i=0}^{N-1}h_i)^2}{\sum_{i=0}^{N-1}h_i^2}
 \ge\frac{\sigma^2D_0}{32L\epsilon}
 \ge\frac{1}{64}\left(\frac{R\sigma}{\epsilon}\right)^2.
\end{equation}
By~\eqref{eq:lower-moments}, the total normalized stepsize must satisfy $\sum_{i=0}^{N-1}h_i\ge \tfrac{LR^2}{8\epsilon}$. To derive a lower bound on $N$ from $\sum_{i=0}^{N-1}h_i\ge\tfrac{LR^2}{8\epsilon}$, we split the sum at $H:=\tfrac{16L\epsilon}{\sigma^2}$. Using~\eqref{eq:lower-moments}, we obtain
\begin{equation*}
 \sum_{i\in\{j:\,h_j>H\}}h_i
 \le\frac{1}{H}\sum_{i=0}^{N-1}h_i^2
 \le\frac{D_0}{8}.
\end{equation*}
Consequently,~\eqref{eq:lower-moments} further implies that
\begin{equation}\label{eq:lower-restricted-sum}
 \sum_{i\in\{j:\,h_j\in[0,H]\}}h_i
 =\sum_{i=0}^{N-1}h_i-\sum_{i\in\{j:\,h_j>H\}}h_i
 \ge\frac{D_0}{4}-\frac{D_0}{8}
 \ge\frac{LR^2}{16\epsilon}.
\end{equation}
To bound $\sum_{i\in\{j:\,h_j\in[0,H]\}}h_i$ from above in terms of $N$, we integrate a bound on $\#\{i:h_i\in[s,H]\}$ over $s$.
Assumption~\ref{ass:oracle} permits exact gradients. Thus, $\D_N(h)\le\epsilon$ guarantees $f(x_N)-f_\star\le\epsilon$ for gradient descent with steps $\tfrac{h_k}{L}$ on any $L$-smooth, $\tfrac{3\epsilon}{R^2}$-strongly convex function $f$ from any $x_0$ with $\norm{x_0-x_\star}=R$. Strong convexity gives
\begin{equation*}
 \frac{3\epsilon}{2R^2}\norm{x_N-x_\star}^2
 \le f(x_N)-f_\star\le\epsilon \qquad \text{and}
 \qquad
 \frac{\norm{x_N-x_\star}^2}{\norm{x_0-x_\star}^2}\le\frac23.
\end{equation*}
The inequality $\tfrac{\norm{x_N-x_\star}^2}{\norm{x_0-x_\star}^2}\le\tfrac23$ holds for every $x_0\in\R^d\setminus\{x_\star\}$ since the scaling $(x_0,f(\cdot))\mapsto(\lambda x_0,\lambda^2 f(\tfrac{\cdot}{\lambda}))$, with $\lambda=\tfrac{R}{\norm{x_0-x_\star}}$, preserves the distance ratio, $L$-smoothness, and $\tfrac{3\epsilon}{R^2}$-strong convexity. Applying gradient descent to $\tfrac{f(\cdot)}{L}$ with steps $h_k$ gives the same iterates on the $1$-smooth, $\tfrac{1}{\kappa}$-strongly convex class, where $\kappa=\tfrac{LR^2}{3\epsilon}\in(1,\infty)$. Thus, by~\cite[Theorem~2.2]{jeong2026silver}, for every $s\in(0,\kappa]$, we always have
\begin{equation}\label{eq:step-count}
 \#\{i:h_i\in[s,\infty)\}\le CNs^{-\rho},
\end{equation}
where $C>0$ is a universal constant.

Replacing $h_i$ by $\min\{h_i,\kappa\}$ in the summation term in~\eqref{eq:lower-restricted-sum} preserves its lower bound, since any term reduced by this truncation contributes $\kappa=\tfrac{LR^2}{3\epsilon}>\tfrac{LR^2}{16\epsilon}$. Integrating~\eqref{eq:step-count} now gives, 
\begin{align*}
 \frac{LR^2}{16\epsilon}
 &\le \sum_{i\in\{j:\,h_j\in[0,H]\}}\min\{h_i,\kappa\}
 =\int_0^{\min\{H,\kappa\}}\#\{i:h_i\in[s,H]\}\,ds\\
 &\le CN\int_0^{\min\{H,\kappa\}}s^{-\rho}\,ds
 =\frac{CN}{1-\rho}\min\{H,\kappa\}^{1-\rho}.
\end{align*}
Substituting $H=\tfrac{16L\epsilon}{\sigma^2}$ and $\kappa=\tfrac{LR^2}{3\epsilon}$ further gives
\begin{equation*}
 N\ge\frac{(1-\rho)LR^2}{16C\epsilon}
 \max\{H^{\rho-1},\kappa^{\rho-1}\}
 =\Omega\!\left(
 \left(\frac{LR^2}{\epsilon}\right)^\rho
 +\left(\frac{LR^2}{\epsilon}\right)^\rho
 \left(\frac{R\sigma}{\epsilon}\right)^{2(1-\rho)}
 \right),
\end{equation*}
which proves~\eqref{eq:lower} by combining with~\eqref{eq:lower-third} and minimizing over $N$ in~\eqref{eq:optimal-calls}.
\end{proof}

We next restrict the normalized stepsizes to $[0,2]$ and determine the optimal iteration complexity under this restriction.

\begin{corollary}[Iteration complexity for normalized stepsizes at most $2$]\label{cor:bounded-steps}
Under Assumption~\ref{ass:oracle}, for every $\epsilon\in(0,\tfrac{LR^2}{4}]$, the minimum horizon in~\eqref{eq:optimal-calls} restricted to schedules within $[0,2]^N$ satisfies
\begin{equation*}
  \min\bigl\{N\in\mathbb N:\ \exists\,h\in[0,2]^N\text{ with }\D_N(h)\le\epsilon\bigr\}=\Theta\!\left(\frac{LR^2}{\epsilon}+\left(\frac{R\sigma}{\epsilon}\right)^2\right).
\end{equation*}
\end{corollary}

\begin{proof}
We consider a fixed iteration horizon $N\in\mathbb N$ and schedule $h\in[0,2]^N$ satisfying $\D_N(h)\le\epsilon$. By~\eqref{eq:suffix}, $D_0=1+2\sum_{i=0}^{N-1}h_i\le1+4N$. It follows~\eqref{eq:normal} and~\eqref{eq:huber} that
\begin{equation*}
  \epsilon\ge\D_N(h)\ge\frac{\sigma^2\gamma_0}{2LD_0}=\frac{LR^2}{2D_0}\ge\frac{LR^2}{2(1+4N)}.
\end{equation*}
Thus, $N\ge\tfrac{LR^2}{8\epsilon}-\tfrac{1}{4}\ge\tfrac{LR^2}{16\epsilon}$ for $\epsilon\in(0,\tfrac{LR^2}{4}]$. Together with~\eqref{eq:lower-third}, this gives $N=\Omega(\tfrac{LR^2}{\epsilon}+(\tfrac{R\sigma}{\epsilon})^2)$. On the other hand, the matching upper bound follows from~\eqref{eq:classical}, since the linearly decreasing schedule in~\cite[Theorem~3.4]{liu2023revisiting} satisfies $h_k\in[0,\tfrac12]$ for all $k$.
\end{proof}

It has already been shown in~\cite{grimmer2026exact} that~\eqref{eq:huber} holds as an equality for every $h\in[0,\tfrac{3}{2}]^N$, and the optimal schedule in this class is globally optimal for $\gamma_0\in[0,\tfrac{3\sqrt{3}}{2}\sqrt N]$. Even if we allow normalized stepsizes up to $2$, Corollary~\ref{cor:bounded-steps} demonstrates that the optimal iteration complexity remains $\Theta(\tfrac{LR^2}{\epsilon})$ when $\sigma\in(0,\tfrac{\epsilon}{R}]$. In the same regime of $\sigma\in(0,\tfrac{\epsilon}{R}]$, the lower bound in~\eqref{eq:lower} is of order $(\tfrac{LR^2}{\epsilon})^\rho$. Since $\rho\in(0,1)$, closing this gap requires allowing large stepsizes $h_k > 2$.

\section{A Predetermined Schedule Attaining the Lower Bound}

In this section, we first introduce three rules for composing stepsize schedules and bound the effect of gradient noise under each rule. We then develop a strategy for combining these rules to construct an explicit predetermined stepsize schedule. Finally, we show that the iteration complexity achieved by our proposed predetermined stepsize schedule matches~\eqref{eq:lower} up to a universal constant factor.

\subsection{Three composition rules and their performance bounds}
We adapt the primitive--primitive (PP) and primitive--dominant (PD) joins in~\cite{zhang2026accelerated} to stochastic gradients. We retain the formulas for the inserted stepsizes, which also appear in the $s$-join and $f$-join in~\cite{grimmer2024composing}, and track the noise introduced by each composition. In the deterministic PD rule, the right block must be dominant. In our construction, we build this block from the empty list using Huber-to-Huber (HH) prepends and PD joins.

We build \emph{primitive blocks} recursively, starting with the empty list and joining two previously constructed blocks by PP.

\begin{definition}[Primitive--primitive join (PP)]\label{def:pp}
A primitive block $A$ has parameters
\begin{equation}\label{eq:pq}
 p(A):=1+\sum_{i=0}^{|A|-1} A_i\qquad \text{and} \qquad
 q(A):=\sum_{i=0}^{|A|-1} A_i^2\left(\prod_{j=i+1}^{|A|-1}(1-A_j)^2\right),
\end{equation}
where $A_i$ is the $i$th component in block $A$.
The empty block is a primitive block with $(p(\emptyset),q(\emptyset))=(1,0)$. For $(\tau,\eta)\in\mathbb{R}_{>0}^2$, let
\begin{equation*}
\Phi(\tau,\eta):=\frac{\tau+\eta+\sqrt{(\tau+\eta)^2+4\tau\eta}}{2}.
\end{equation*}
Given primitive blocks $A$ and $B$, the PP rule uses the normalized stepsize $s$ from~\cite{zhang2026accelerated} to form
\begin{equation}\label{eq:pp-join}
 \operatorname{ConPP}(A,B):=A\mathbin\|(s)\mathbin\|B,\qquad
 \text{where}\ \ s:=1+\frac{p(A)p(B)}{\Phi(p(A),p(B))}.
\end{equation}
Its parameters are
\begin{equation}\label{eq:pp-state}
\begin{aligned}
 p(\operatorname{ConPP}(A,B))&=\Phi(p(A),p(B)) \\
 \text{and} \quad
 q(\operatorname{ConPP}(A,B))&=\frac{p(A)^2}{p(\operatorname{ConPP}(A,B))^2}q(A)+q(B)+\frac{s^2}{p(B)^2}.
\end{aligned}
\end{equation}
\end{definition}
In both rules below (see Definitions~\ref{def:hh}--\ref{def:pd}), we index each block from zero. The parameters of block $B$ are $D_0(B)=1+2\sum_{j=0}^{|B|-1}B_j$ from~\eqref{eq:suffix} and the noise coefficient $\nu(B)$, where $B_j$ is the $j$th component in block $B$.

\begin{definition}[Huber-to-Huber prepend (HH)]\label{def:hh}
Let $B$ be the empty block with parameters $(D_0(\emptyset),\nu(\emptyset))=(1,0)$ or the output of an HH prepend or a PD join. By choosing a normalized stepsize $s$ according to
\begin{equation}\label{eq:cap}
 s\in[0,\operatorname{cap}(D_0(B))],\qquad \text{where} \ \ \operatorname{cap}(D_0(B))
 :=1+\frac{2}{1+\sqrt{1+\frac{8}{D_0(B)}}},
\end{equation}
the HH rule forms $h=(s)\mathbin\|B$ of length $1+|B|$, with $h_0=s$ and $h_{1+j}=B_j$ for $j\in\{0,\ldots,|B|-1\}$. Its parameters are
\begin{equation}\label{eq:hh}
 D_0(h)=D_0(B)+2s\qquad \text{and} \qquad \nu(h)=\nu(B)+\frac{s^2}{D_0(B)}.
\end{equation}
A schedule $h$ of length $N$ is a \emph{pure HH schedule} if it can be built from the empty block by HH alone. Equivalently, starting with $D_N=1$ and taking $i\in\{0,\ldots,N-1\}$ in decreasing order, choose
\begin{equation}\label{eq:pure-hh}
 h_i\in[0,\operatorname{cap}(D_{i+1})]\qquad \text{and} \qquad D_i=D_{i+1}+2h_i.
\end{equation}
An HH step $h_i$ is \emph{capped} if $h_i=\operatorname{cap}(D_{i+1})$ and \emph{free} if $h_i\in[0,\operatorname{cap}(D_{i+1}))$.
\end{definition}

\begin{definition}[Primitive--dominant join (PD)]\label{def:pd}
Let $A$ be a primitive block as in Definition~\ref{def:pp}. As in Definition~\ref{def:hh}, let $B$ be empty or the output of an HH prepend or a PD join. Each empty input has parameters $(1,0)$.
The PD rule uses the normalized stepsize $s$ from~\cite{zhang2026accelerated} to form
\begin{equation}\label{eq:pd-join}
 h:=\operatorname{ConPD}(A,B)=A\mathbin\|(s)\mathbin\|B\qquad \text{and} \qquad
 s:=\beta_{p(A)}(D_0(B))=1+\frac{2p(A)}{1+\sqrt{1+\frac{8p(A)}{D_0(B)}}}.
\end{equation}
The block $h$ has length $|A|+1+|B|$, with $h_j=A_j$ for $j\in\{0,\ldots,|A|-1\}$, $h_{|A|}=s$, and $h_{|A|+1+j}=B_j$ for $j\in\{0,\ldots,|B|-1\}$. Its parameters are
\begin{equation}\label{eq:pd-state}
\begin{aligned}
 D_0(h)&=\mathcal U_{p(A)}(D_0(B))
 :=\frac{D_0(B)+4p(A)+\sqrt{D_0(B)^2+8p(A)D_0(B)}}{2}\\
 \text{and} \quad \nu(h)&=\nu(B)+\frac{p(A)^2q(A)}{D_0(h)}+\frac{s^2}{D_0(B)}.
\end{aligned}
\end{equation}
If $A=\emptyset$, then $p(A)=1$ and $q(A)=0$, so PD reduces to HH with $s=\operatorname{cap}(D_0(B))$.
\end{definition}

The following theorem bounds the expected terminal error after each composition. The coefficients $q$ and $\nu$ account for the noise in the input blocks and at the inserted step.

\begin{theorem}[Performance bounds for PP, HH, and PD]\label{thm:cert}
Under Assumption~\ref{ass:oracle}, let $x_N$ be generated by~\eqref{eq:sgd} with normalized stepsize schedule $h$ of length $N$. The following bounds hold almost surely.
\begin{enumerate}
\item[(i)] \textbf{PP.} Let $A$ and $B$ be primitive blocks as in Definition~\ref{def:pp}. If $h=\operatorname{ConPP}(A,B)$ with $s=1+\tfrac{p(A)p(B)}{\Phi(p(A),p(B))}$ as in~\eqref{eq:pp-join}, then
\begin{equation}\label{eq:pp-risk}
 \E[f(x_N)-f_\star]
 \le \frac{L\norm{x_0-x_\star}^2}{2(2p(h)-1)}
      +\frac{\sigma^2}{2L}\frac{p(h)^2q(h)}{2p(h)-1}.
\end{equation}
\item[(ii)] \textbf{HH.} Let $B$ be an admissible input to HH as in Definition~\ref{def:hh}. If $h=(s)\mathbin\|B$ with $s\in[0,\operatorname{cap}(D_0(B))]$ as in~\eqref{eq:cap}, then
\begin{equation}\label{eq:hh-risk}
 \E[f(x_N)-f_\star]
 \le \frac{L\norm{x_0-x_\star}^2}{2D_0(h)}
      +\frac{\sigma^2}{2L}\left(\nu(B)+\frac{s^2}{D_0(B)}\right).
\end{equation}
\item[(iii)] \textbf{PD.} Let $A$ be a primitive block as in Definition~\ref{def:pp} and let $B$ be an admissible input to HH as in Definition~\ref{def:hh}. If $h=\operatorname{ConPD}(A,B)$ with $s=\beta_{p(A)}(D_0(B))$ as in~\eqref{eq:pd-join}, then
\begin{equation}\label{eq:pd-risk}
 \E[f(x_N)-f_\star]
 \le \frac{L\norm{x_0-x_\star}^2}{2D_0(h)}
      +\frac{\sigma^2}{2L}\left(\nu(B)+\frac{p(A)^2q(A)}{D_0(h)}+\frac{s^2}{D_0(B)}\right).
\end{equation}
\end{enumerate}
In particular, every schedule constructed from the empty block by HH and PD satisfies
\begin{equation}\label{eq:join-risk}
 \D_N(h)\le\frac{LR^2}{2D_0(h)}+\frac{\sigma^2}{2L}\nu(h).
\end{equation}
For every pure HH schedule, equality holds in~\eqref{eq:huber}.
\end{theorem}

\begin{proof}
We first translate and rescale iterates, function value gaps, gradient estimates, and oracle noise by setting
\begin{equation*}
 x_k\leftarrow x_k-x_\star,\qquad
 f(z)\leftarrow\frac{f(z+x_\star)-f_\star}{L},\qquad
 g_k\leftarrow\frac{g_k}{L},\qquad \text{and} \qquad
 \bar\sigma\leftarrow\frac{\sigma}{L}.
\end{equation*}
In these variables, $x_\star=0$, $f_\star=0$, and $f$ is convex and $1$-smooth. By~\eqref{eq:unbiasedness}--\eqref{eq:sgd}, we have
$x_{k+1}=x_k-h_kg_k$, $\E_k[g_k]=\nabla f(x_k)$, and $\E_k[\norm{g_k-\nabla f(x_k)}^2]\le\bar\sigma^2$.
Applying the smooth convex interpolation inequality~\cite[Corollary~1]{taylor2017smooth}
with $L=1$ to any two points $\{x_i,x_j\}\subset\R^d$ gives
\begin{equation}\label{eq:interpolation}
 Q_{ij}:=f(x_i)-f(x_j)-\inner{\nabla f(x_j)}{x_i-x_j}
 -\tfrac12\norm{\nabla f(x_i)-\nabla f(x_j)}^2\ge0.
\end{equation}
Since $f(0)=0$ and $\nabla f(0)=0$, the $1$-smoothness leads to
\begin{equation}\label{eq:quadratic-model}
 f(z)\le\tfrac12\norm{z}^2\quad\forall z\in\R^d.
\end{equation}
By the convexity at $x_j$ and~\eqref{eq:quadratic-model} at $z=\nabla f(x_j)$, we know that
\begin{equation}\label{eq:origin-gap}
 Q_{*j}:=\inner{\nabla f(x_j)}{x_j}-f(x_j)-\tfrac12\norm{\nabla f(x_j)}^2
 \ge\tfrac12\norm{\nabla f(x_j)}^2-f(\nabla f(x_j))\ge0.
\end{equation}

All iterates and oracle outputs are square integrable by induction using~\eqref{eq:sgd},~\eqref{eq:unbiasedness}, and Lipschitz continuity of $\nabla f$. We index each composition from zero and include all prior oracle outputs in $\mathcal H_0$. Thus $\E$ conditions on the history at the start of the composition. For a block starting at index $j$, we apply~\eqref{eq:primitive-claim} or~\eqref{eq:tail-claim} conditionally on $\mathcal H_j$ and then condition on $\mathcal H_0$. Since $\mathcal H_0\subseteq\mathcal H_j$, the tower property~\cite[Theorem~4.1.13(ii)]{durrett2019probability} gives $\E[\E_j[Z]]=\E[Z]$ for every integrable $Z$.

\paragraph{(i) PP}
Let $E=A\mathbin\|(s)\mathbin\|B$ be the PP join in Definition~\ref{def:pp}. Since $\Phi(\tau,\eta)=\tau+\eta+\tfrac{\tau\eta}{\Phi(\tau,\eta)}$, summing the steps in~\eqref{eq:pp-join} gives $p(E)=\Phi(p(A),p(B))$. The identity $\prod_{j=0}^{|A|-1}(1-A_j)^2=p(A)^{-2}$ holds for the empty block and is preserved by PP because $(s-1)p(E)=p(A)p(B)$. Splitting the sum for $q(E)$ in~\eqref{eq:pq} at the inserted step $s$ gives~\eqref{eq:pp-state}.

For a primitive block $A=(A_0,\ldots,A_{|A|-1})$, define
\begin{equation}\label{eq:primitive-energy}
\begin{aligned}
 P_A:={}&\frac12\norm{x_0}^2-\sum_{j=0}^{|A|-1} A_j Q_{*j}-(p(A)-1)f(x_{|A|})\\
 &-\frac12\norm{x_{|A|}}^2-\frac12 p(A)(p(A)-1)\norm{\nabla f(x_{|A|})}^2.
\end{aligned}
\end{equation}
For every convex $1$-smooth $f$ satisfying~\eqref{eq:quadratic-model}, we prove by induction that
\begin{equation}\label{eq:primitive-claim}
 \E[P_A]\ge -\frac{\bar\sigma^2}{2}p(A)^2q(A).
\end{equation}
For the empty block both sides vanish. Suppose~\eqref{eq:primitive-claim} holds for $A$ and $B$. In the join $E$, set $i=|A|$ and $N=|E|$, so $P_B$ starts at $x_{i+1}$. In sums ending at $N$, use the weight $E_N=1$ for the terminal gradient. With $\zeta=\sum_{j=i}^{N-1}E_j(g_j-\nabla f(x_j))$, summing~\eqref{eq:sgd} gives
\begin{equation}\label{eq:pp-update}
 \sum_{j=i+1}^N E_j\nabla f(x_j)=x_i-s\nabla f(x_i)-\zeta-x_N+\nabla f(x_N).
\end{equation}
Set $k=\tfrac{p(E)^2}{p(B)^2}$ and $\theta=\tfrac{k-1}{2}$. By~\eqref{eq:interpolation} and~\eqref{eq:origin-gap},
\begin{equation}\label{eq:pp-difference}
 Q_{rj}-Q_{*j}=f(x_r)-\tfrac12\norm{\nabla f(x_r)}^2
 -\inner{\nabla f(x_j)}{x_r-\nabla f(x_r)}.
\end{equation}
By~\eqref{eq:primitive-energy}, the terms in $P_E-P_A-kP_B$ involving $Q_{*j}$ for $j\in\{i+1,\ldots,N\}$ sum to $2\theta\sum_{j=i+1}^N E_jQ_{*j}-2\theta Q_{*N}$, since $E_N=1$. To expand the sum, add~\eqref{eq:pp-difference} for $r=i$ and $r=N$, multiply by $\theta E_j$, and sum over $j\in\{i+1,\ldots,N\}$. Substituting~\eqref{eq:pp-update} and using $\sum_{j=i+1}^N E_j=p(B)$ and $\theta(p(B)+1-s)=p(A)-1+s$ from~\eqref{eq:pp-join} gives
\begin{equation}\label{eq:pp-energy}
\begin{aligned}
 P_E-P_A-kP_B={}&\frac{k}{2}\bigl(\norm{x_i-s\nabla f(x_i)}^2-\norm{x_{i+1}}^2\bigr)
 +\theta(s-1)Q_{Ni}\\
 &+\theta\sum_{j=i+1}^{N}E_j(Q_{ij}+Q_{Nj})\\
 &-\theta\inner{\zeta}{x_i-\nabla f(x_i)+x_N-\nabla f(x_N)}.
 \end{aligned}
\end{equation}

To bound the last inner product in~\eqref{eq:pp-energy}, first apply~\eqref{eq:interpolation} and~\eqref{eq:pp-difference} with $x_r=x_N$ and $x_j$ replaced by a fixed $z$. After taking $\E_i$, the inequality holds almost surely for all $z\in\mathbb Q^d$ simultaneously and hence for all $z\in\R^d$ by continuity. Substituting $z=x_j$ now gives
\begin{equation*}
Q_{*j}+\E_i\!\left[f(x_N)-\tfrac12\norm{\nabla f(x_N)}^2\right]
 -\inner{\nabla f(x_j)}{\E_i[x_N-\nabla f(x_N)]}\ge0.
\end{equation*}
Subtracting the left-hand side from $Q_{Nj}$, summing with weights $E_j$, and taking $\E_i$ gives, by~\eqref{eq:pp-difference},
\begin{equation*}
\begin{aligned}
 \E_i\sum_{j=i+1}^N E_j Q_{Nj}
 &\ge-\E_i\biggl\langle\sum_{j=i+1}^N E_j\nabla f(x_j),
 x_N-\nabla f(x_N)-\E_i[x_N-\nabla f(x_N)]\biggr\rangle\\
 &=\E_i[\inner{\zeta}{x_N-\nabla f(x_N)}]
 +\E_i\bigl[\norm{x_N-\nabla f(x_N)-\E_i[x_N-\nabla f(x_N)]}^2\bigr]\\
 &\ge\E_i[\inner{\zeta}{x_i-\nabla f(x_i)+x_N-\nabla f(x_N)}].
\end{aligned}
\end{equation*}
The equality follows from~\eqref{eq:pp-update} and $\E_i[\zeta]=0$ by~\eqref{eq:unbiasedness}. The last inequality uses the $\mathcal H_i$-measurability of $x_i$. Also,~\eqref{eq:unbiasedness} gives $\E_i[\norm{x_{i+1}}^2]\le\norm{x_i-s\nabla f(x_i)}^2+s^2\bar\sigma^2$. Since $s>1$ and $\theta>0$, taking expectations in~\eqref{eq:pp-energy} and applying~\eqref{eq:primitive-claim} to $A$ and conditionally to $B$ yields
\begin{equation*}
 \E[P_E]\ge\E[P_A]+k\E[P_B]-\tfrac12ks^2\bar\sigma^2
 \ge-\frac{\bar\sigma^2}{2}\bigl(p(A)^2q(A)+kp(B)^2q(B)+ks^2\bigr)
 =-\frac{\bar\sigma^2}{2}p(E)^2q(E)
\end{equation*}
by~\eqref{eq:pp-state}. This completes the induction.

To bound $P_A$, we complete the square in the last two terms of~\eqref{eq:primitive-energy}. Using the definition of $Q_{*,|A|}$ in~\eqref{eq:origin-gap}, we obtain
\begin{equation*}
 \frac12\norm{x_{|A|}}^2+\frac{p(A)(p(A)-1)}{2}\norm{\nabla f(x_{|A|})}^2
 =p(A)f(x_{|A|})+p(A)Q_{*,|A|}+\frac12\norm{x_{|A|}-p(A)\nabla f(x_{|A|})}^2.
\end{equation*}
Substituting into~\eqref{eq:primitive-energy} and using $Q_{*j}\ge0$ gives $P_A\le\tfrac12\norm{x_0}^2-(2p(A)-1)f(x_{|A|})$. Taking expectations for $A=h$ and combining with~\eqref{eq:primitive-claim}, we obtain
\begin{equation*}
 -\frac{\bar\sigma^2}{2}p(h)^2q(h)
 \le \E[P_h]
 \le \frac12\norm{x_0}^2-(2p(h)-1)\E[f(x_N)].
\end{equation*}
Solving for $\E[f(x_N)]$ and reversing the translation and rescaling gives~\eqref{eq:pp-risk}.

\paragraph{Induction for HH and PD}
For every convex $1$-smooth $f$ satisfying~\eqref{eq:quadratic-model} and every block $B$ built from the empty block by HH and PD, we prove
\begin{equation}\label{eq:tail-claim}
\E[f(x_{|B|})]\le\frac{\norm{x_0}^2}{2D_0(B)}+\frac{\bar\sigma^2}{2}\nu(B).
\end{equation}
For $B=\emptyset$, Definition~\ref{def:hh} gives $D_0(B)=1$ and $\nu(B)=0$, so~\eqref{eq:tail-claim} follows from~\eqref{eq:quadratic-model}.

Suppose~\eqref{eq:tail-claim} holds for $B$. Write $h=A\mathbin\|(s)\mathbin\|B$, with $A=\emptyset$ for HH and $A$ primitive for PD. Set $i=|A|$, so $D_{i+1}=D_0(B)$ by~\eqref{eq:suffix}. For $\lambda\in[0,1]$ and $z\in\R^d$, convexity,~\eqref{eq:quadratic-model}, and $1$-smoothness at $x_i$ give
\begin{equation*}
\begin{aligned}
 f\bigl(z+\lambda(x_i-\nabla f(x_i))\bigr)
 &\le(1-\lambda)f(z)+\lambda f(z+x_i-\nabla f(x_i))\\
 &\le\tfrac12\norm{z}^2+\lambda\bigl(f(x_i)-\tfrac12\norm{\nabla f(x_i)}^2\bigr).
 \end{aligned}
\end{equation*}
Subtracting $\lambda(f(x_i)-\tfrac12\norm{\nabla f(x_i)}^2)$ from the left-hand side gives a convex $1$-smooth objective satisfying~\eqref{eq:quadratic-model}. Thus~\eqref{eq:tail-claim} applies even though $0$ need not minimize the translated objective. Its iterates are $x_j-\lambda(x_i-\nabla f(x_i))$ for $j=i+1,\ldots,N$, with unchanged oracle outputs. Since both translations are $\mathcal H_i$-measurable, we can apply~\eqref{eq:tail-claim} conditionally on $\mathcal H_{i+1}$. Taking $\E_i$ gives
\begin{equation}\label{eq:tail-input}
\begin{aligned}
 \E_i[f(x_N)]\le{}&\lambda\bigl(f(x_i)-\tfrac12\norm{\nabla f(x_i)}^2\bigr)
 +\frac{\norm{(1-\lambda)x_i-(s-\lambda)\nabla f(x_i)}^2}{2D_{i+1}}\\
 &+\frac{\bar\sigma^2}{2}\left(\nu(B)+\frac{s^2}{D_{i+1}}\right).
 \end{aligned}
\end{equation}
Indeed, by~\eqref{eq:sgd} in the rescaled variables, the translated starting point is $(1-\lambda)x_i-(s-\lambda)\nabla f(x_i)-s(g_i-\nabla f(x_i))$. In its squared norm, the cross term has zero conditional expectation and the noise contributes at most $s^2\bar\sigma^2$ by~\eqref{eq:unbiasedness}.

\paragraph{(ii) HH}
Here $i=0$ and $D_0=D_1+2s$. If $s=0$,~\eqref{eq:tail-input} with $\lambda=0$ proves~\eqref{eq:tail-claim} by~\eqref{eq:hh}. For $s\in(0,\operatorname{cap}(D_1)]$, choose $\lambda=\tfrac{s}{D_0-1}\in[0,\tfrac12]$. Using~\eqref{eq:origin-gap} at $j=0$ and completing the square in $x_0$ and $\nabla f(x_0)$ gives
\begin{equation*}
\begin{aligned}
 &\frac12\norm{x_0}^2-D_0\left(\lambda\bigl(f(x_0)-\tfrac12\norm{\nabla f(x_0)}^2\bigr)
 +\frac{\norm{(1-\lambda)x_0-(s-\lambda)\nabla f(x_0)}^2}{2D_1}\right)\\
 &\qquad=D_0\lambda Q_{*0}
 +\frac{s(2(D_0-1)-D_0s)}{2D_1(D_0-1)^2}\norm{x_0-D_0\nabla f(x_0)}^2\ge0.
 \end{aligned}
\end{equation*}
Indeed, $\operatorname{cap}(D_1)$ in~\eqref{eq:cap} is the larger root of $2(D_1+2s-1)-(D_1+2s)s=0$, and the smaller root is nonpositive. Thus~\eqref{eq:tail-input} and~\eqref{eq:hh} prove~\eqref{eq:tail-claim} for $h$.

\paragraph{(iii) PD}
Take $\lambda=\tfrac{2p(A)}{D_0}$. By~\eqref{eq:pd-join} and~\eqref{eq:pd-state}, $1-\lambda=\sqrt{\tfrac{D_{i+1}}{D_0}}$ and $s-\lambda=(p(A)+1)(1-\lambda)$. Substituting into~\eqref{eq:tail-input} and using~\eqref{eq:origin-gap} gives
\begin{equation*}
\begin{aligned}
 &D_0\left(\lambda\bigl(f(x_i)-\tfrac12\norm{\nabla f(x_i)}^2\bigr)
 +\frac{\norm{(1-\lambda)x_i-(s-\lambda)\nabla f(x_i)}^2}{2D_{i+1}}\right)\\
 &\quad=2p(A)f(x_i)-p(A)\norm{\nabla f(x_i)}^2
 +\tfrac12\norm{x_i-(p(A)+1)\nabla f(x_i)}^2\\
 &\quad=\tfrac12\norm{x_i}^2+(p(A)-1)f(x_i)
 +\tfrac{p(A)(p(A)-1)}{2}\norm{\nabla f(x_i)}^2-(p(A)+1)Q_{*i}\\
 &\quad\le\tfrac12\norm{x_0}^2-P_A
 \end{aligned}
\end{equation*}
by~\eqref{eq:primitive-energy}. Taking expectations in~\eqref{eq:tail-input} and applying~\eqref{eq:primitive-claim} therefore yields
\begin{equation*}
 \E[f(x_N)]\le\frac{\norm{x_0}^2}{2D_0}+\frac{\bar\sigma^2}{2}
 \left(\nu(B)+\frac{s^2}{D_{i+1}}+\frac{p(A)^2q(A)}{D_0}\right).
\end{equation*}
This proves~\eqref{eq:tail-claim} by~\eqref{eq:pd-state} and completes the induction.

Taking $B=h$ in~\eqref{eq:tail-claim} and restoring the original variables gives
\begin{equation*}
\E[f(x_N)-f_\star] \le\frac{L\norm{x_0-x_\star}^2}{2D_0(h)}+\frac{\sigma^2}{2L}\nu(h).
\end{equation*}
Substituting $\nu(h)$ from~\eqref{eq:hh} and~\eqref{eq:pd-state} gives~\eqref{eq:hh-risk} and~\eqref{eq:pd-risk}, respectively. Taking the supremum in~\eqref{eq:risk} gives~\eqref{eq:join-risk}. For a pure HH schedule, iterating~\eqref{eq:hh} gives $\nu(h)=\sum_{i=0}^{N-1}\tfrac{h_i^2}{D_{i+1}}$, so~\eqref{eq:join-risk} matches~\eqref{eq:huber}.
\end{proof}

\begin{remark}
For a pure HH schedule, Theorem~\ref{thm:cert} and~\eqref{eq:normal} give $\tfrac{2L}{\sigma^2}\D_N(h)=\tfrac{\gamma_0}{D_0(h)}+\nu(h)$. Since every HH step is smaller than $2$ (see~\eqref{eq:cap}), Corollary~\ref{cor:bounded-steps} implies that HH alone requires $\Omega(\tfrac{LR^2}{\epsilon})$ iterations for $\epsilon\in(0,\tfrac{LR^2}{4}]$. When $\sigma\in(0,\tfrac{\epsilon}{R}]$, the bound in~\eqref{eq:lower} is of order $(\tfrac{LR^2}{\epsilon})^\rho$. To close this gap, we next use PP and PD to introduce larger steps and apply~\eqref{eq:join-risk} to bound the resulting error.
\end{remark}

\subsection{Construction of the predetermined stepsize schedule}\label{sec:construction}

The schedule consists of a prefix that may contain normalized stepsizes larger than $2$ and a suffix $B$ built by HH alone. Starting with $h=B$, we form the prefix by attaching primitive blocks $A_1,\ldots,A_s$ using PD. For $j\in\{1,\ldots,s\}$ in decreasing order, we set
\begin{equation}\label{eq:assemble}
 h\gets\operatorname{ConPD}(A_j,h).
\end{equation}
We first give two ways to construct the primitive blocks in~\eqref{eq:assemble} using PP. Definition~\ref{def:chain} builds a chain by prepending one step at a time. Definition~\ref{def:tree} combines these chains in a binary tree, with a chain at each leaf and a PP join at each internal node.

\begin{definition}[PP chains]\label{def:chain}
Starting from the empty block, prepend one step at a time using PP with an empty left block. For $j\in\mathbb N$, denote the chain of length $j-1$ by $\Pi_j$, so that
\begin{equation}\label{eq:chain-def}
 \Pi_1:=\emptyset\qquad \text{and} \qquad
 \Pi_{j+1}:=\operatorname{ConPP}(\emptyset,\Pi_j).
\end{equation}
\end{definition}

\begin{definition}[Recursive primitive blocks]\label{def:tree}
Let's fix $(m_0,K_0)\in[1,\infty)\times\mathbb N$. For $(\tau,v)\in[1,\infty)\times(0,\infty)$, we define a stepsize block $\mathcal B(\tau,v)$ recursively as follows.
\begin{enumerate}
\item[(i)] If $\tau\in[1,(1+\sqrt{2})m_0)$, we choose the longest chain in Definition~\ref{def:chain} with $p(\Pi_j)\in[1,\tau]$ by setting
\begin{equation}\label{eq:chain-stop}
 \mathcal B(\tau, v):=\Pi_j\qquad\text{where} \ \ 
 j:=\sum_{r=1}^{\lfloor \tau\rfloor}\mathbf 1\{p(\Pi_r)\in[1,\tau]\}.
\end{equation}
The values $p(\Pi_r)$ can be tabulated once using $p(\Pi_1)=1$ and $p(\Pi_{r+1})=\Phi(1,p(\Pi_r))$ by~\eqref{eq:chain-def} and~\eqref{eq:pp-state}.
\item[(ii)] If $(\tau,v)\in[(1+\sqrt{2})m_0,\infty)\times[1,\infty)$, we set
\begin{equation}\label{eq:tree-split}
 \mathcal B(\tau,v):=\operatorname{ConPP}\!\left(
 \mathcal B\!\left((\sqrt{2}-1)\tau,\frac{8v}{3}\right),
 \mathcal B\!\left((\sqrt{2}-1)\tau,\frac{v}{2}\right)\right).
\end{equation}
\item[(iii)] If $(\tau,v)\in[(1+\sqrt{2})m_0,\infty)\times(0,1)$, for $d\in\mathbb N\cap[4K_0,\infty)$, we define
\begin{equation}\label{eq:tree-sequence}
 m_{4K_0}:=\tau\qquad \text{and} \qquad m_{d+1}:=\frac{d-1}{d+1}m_d.
\end{equation}
Starting at $d=4K_0$, we also define $A_d$ recursively by
\begin{equation}\label{eq:tree-join}
 A_d:=
 \begin{cases}
  \Pi_j, & \text{if } \tfrac{m_d}{d}\in(0,m_0),\\[2pt]
  \operatorname{ConPP}\!\left(\mathcal B\!\left(\tfrac{m_d}{d},K_0\right),A_{d+1}\right),
    & \text{if } \tfrac{m_d}{d}\in[m_0,\infty),
 \end{cases}
\end{equation}
where $j$ is given by~\eqref{eq:chain-stop} with $\tau$ replaced by $m_d$. Finally, we set $\mathcal B(\tau,v):=A_{4K_0}$.
\end{enumerate}
\end{definition}

The next lemma bounds the length and the parameters $p(A)$ and $q(A)$ of the block $A$ constructed in Definition~\ref{def:tree}.

\begin{lemma}[Primitive blocks]\label{lem:tree}
For every $\tau\in[1,\infty)$, Definition~\ref{def:tree} with
\begin{equation}\label{eq:tree-parameters}
 m_0=256\qquad \text{and} \qquad K_0=8
\end{equation}
produces a primitive block $A=\mathcal B(\tau,K_0)$ satisfying
\begin{equation}\label{eq:tree-bounds}
 \frac{\tau}{3}\le p(A)\le \tau,\qquad |A|+1\le\min\{\tau,8\tau^\rho\},\qquad \text{and} \qquad q(A)\le256.
\end{equation}
\end{lemma}

\begin{proof}
See Appendix~\ref{app:blocks}.
\end{proof}

The HH rule in Definition~\ref{def:hh} gives an interval of admissible stepsizes at each prepend. To construct an \emph{HH chain}, we fix the last step $b$ and work backward, choosing one step from each interval by the recursion below. The chain can serve as the suffix $B$ in~\eqref{eq:assemble} or as the entire schedule.

\begin{definition}[HH chains]\label{def:hh-chain}
For $(N,b)\in\mathbb N\times[0,\tfrac32]$, let $h^*(b)$ denote the HH chain of length $N$ with last step $b$. For fixed $b$, write $D_i^*=D_i(h^*(b))$ as in~\eqref{eq:suffix}. We construct the chain and the auxiliary scalars $z_i(b)$ starting from $h_{N-1}^*(b)=b$, $z_{N-1}(b)=b$, and $D_{N-1}^*=1+2b$. For $i\in\{N-2,N-3,\ldots,0\}$, we prepend $h_i^*(b)$ to $(h_{i+1}^*(b),\ldots,h_{N-1}^*(b))$ using
\begin{equation}\label{eq:hh-rec}
\begin{aligned}
 y_i&:=\min\!\left\{\frac{\sqrt{1+4z_{i+1}(b)}-1}{2},\,
                  \frac{\operatorname{cap}(D_{i+1}^*)}{D_{i+1}^*}\right\}, \qquad
  h_i^*(b):=D_{i+1}^*y_i,\\
 z_i(b)&:=y_i+\frac{z_{i+1}(b)-y_i-y_i^2}{1+2\operatorname{cap}'(D_{i+1}^*)}, \qquad
 \text{and} \qquad D_i^*:=D_{i+1}^*+2h_i^*(b).
\end{aligned}
\end{equation}
Here, $\operatorname{cap}'$ is the derivative of $\operatorname{cap}$ in~\eqref{eq:cap}.
\end{definition}

We now combine the PP, PD, and HH rules to construct a predetermined stepsize schedule for a given horizon $N$ and initial signal $\gamma_0$.

\begin{definition}[Predetermined stepsize schedule]\label{def:schedule}
Given $N\in\mathbb N$, $\gamma_0$ from~\eqref{eq:normal}, and $\rho$ from~\eqref{eq:silver}, set
\begin{align}
 P&:=\min\!\left\{\left(\frac{N}{16}\right)^{\frac{1}{\rho}},
                  \left(\frac{\gamma_0}{N}\right)^{\frac{1}{2-\rho}}\right\} \label{eq:P-def}\\
 \text{and} \qquad \gamma_{\rm sat}(N)&:=z_0\!\left(\tfrac32\right)D_0\!\left(h^*\!\left(\tfrac32\right)\right)^2,\label{eq:hh-threshold}
\end{align}
where $h^*(b)$ and $z_0(b)$ are given by Definition~\ref{def:hh-chain} for length $N$. Then we choose the normalized schedule $h$ as follows.
\begin{enumerate}
\item[(i)] If $(P^{1-\rho},\gamma_0)\in[0,2]\times[0,\gamma_{\rm sat}(N))$, we take $h=h^*(b)$, where $b\in[0,\tfrac32)$ solves
\begin{equation}\label{eq:case-i}
 z_0(b)D_0(h^*(b))^2=\gamma_0.
\end{equation}

\item[(ii)] If $(P^{1-\rho},\gamma_0)\in[0,2]\times[\gamma_{\rm sat}(N),\infty)$, let $T_q$ denote the HH chain of length $q\in\mathbb N$ with last step $b=\tfrac32$ and set $T_0:=\emptyset$. For each $j\in\{1,\ldots,N\}$, we define the candidate schedule
\begin{equation}\label{eq:chain-candidates}
 h^{(j)}:=\operatorname{ConPD}(\Pi_j,T_{N-j}).
\end{equation}
For every $j\in\{1,\ldots,N-1\}$, we evaluate the following two inequalities:
\begin{equation}\label{eq:chain-test}
 D_0(h^{(j+1)})>D_0(h^{(j)}) \qquad \text{and} \qquad 
 \frac{\gamma_0}{D_0(h^{(j+1)})}+\nu(h^{(j+1)})
 <\frac{\gamma_0}{D_0(h^{(j)})}+\nu(h^{(j)}).
\end{equation}
Take $h=h^{(j)}$ with the smallest $j\in\{1,\ldots,N-1\}$ for which at least one inequality in~\eqref{eq:chain-test} fails. If both inequalities~\eqref{eq:chain-test} hold for all $j\in\{1,\ldots,N-1\}$, we take $h=h^{(N)}$.

\item[(iii)] If $P^{1-\rho}\in(2,\infty)$, use Definition~\ref{def:tree} with~\eqref{eq:tree-parameters} to define $s$ and the blocks $A_j$ for $j\in\{1,\ldots,s\}$ by
\begin{equation}\label{eq:case-iii}
 s:=\left\lfloor\frac{N}{16P^\rho}\right\rfloor\qquad \text{and} \qquad
 A_j:=\mathcal B\left(1+(P-1)\frac{s-j+1}{s},K_0\right).
\end{equation}
Define the length $q$ and the linearly decreasing suffix $B$ by
\begin{equation}\label{eq:linear-tail}
 q:=N-\sum_{j=1}^s(|A_j|+1)\qquad \text{and} \qquad
 B:=\left(1,\frac{q-1}{q},\ldots,\frac1q\right).
\end{equation}
After initializing $h=B$, for $j\in\{s,s-1,\ldots,1\}$ in the decreasing order, we prepend $A_j$ and one additional step to the current block $h$ using the PD rule
\begin{equation*}
 h\gets\operatorname{ConPD}(A_j,h)
 =A_j\mathbin\|\left(1+\frac{2p(A_j)}{1+\sqrt{1+\frac{8p(A_j)}{D_0(h)}}}\right)\mathbin\|h.
\end{equation*}
After the final join, $h$ is the normalized schedule of length $N$.
\end{enumerate}
% In all three cases, use $h$ in~\eqref{eq:sgd}.
\end{definition}

The next lemma verifies that the schedule is well-defined and justifies the choice of $b$ in Definition~\ref{def:schedule}(i)--(ii).

\begin{lemma}[Well-posedness of the schedule]\label{lem:hh-rec}
Let's fix $N\in\mathbb N$ and $\gamma_0\in[0,\infty)$. For $b\in[0,\tfrac32]$, let $h^*(b)$ and $z_i(b)$ be as defined in Definition~\ref{def:hh-chain}. Write $h^*=h^*(b)$, $z_i=z_i(b)$, and $D_i^*=D_i(h^*)$. For $h\in\R_{\ge0}^N$, we consider $D_i=D_i(h)$ as in~\eqref{eq:suffix}. For $i\in\{0,\ldots,N-1\}$, by setting
\begin{equation}\label{eq:hh-coeff}
 r_i=\frac{h_i^*}{D_{i+1}^*},\qquad
 \mu_i=2(z_i-r_i),\qquad \text{and} \qquad w_i=h_i-r_iD_{i+1},
\end{equation}
the following results \emph{(i)}--\emph{(vi)} hold.

\emph{(i)} Definition~\ref{def:schedule} specifies a unique schedule of length $N$.

\emph{(ii)} For $u\in[1,\infty)$, $\operatorname{cap}(u)$ increases with $u$ and $\tfrac{\operatorname{cap}(u)}{u}$ decreases with $u$. For each $b\in[0,\tfrac32]$, Definition~\ref{def:hh-chain} determines a unique $h^*(b)$ satisfying~\eqref{eq:pure-hh}. If step $i$ of $h^*$ is capped in the sense of Definition~\ref{def:hh}, then every step earlier than $i$ is also capped. For each capped step $i\in\{0,\ldots,N-2\}$, we have
\begin{equation}\label{eq:cap-growth}
 z_{i+1}(D_{i+1}^*)^2>2D_{i+1}^*+1\qquad \text{and} \qquad
 z_i(D_i^*)^2-z_{i+1}(D_{i+1}^*)^2\ge12.
\end{equation}
Every step of $T_N=h^*(\tfrac32)$ in Definition~\ref{def:schedule}(ii) is capped, and $\gamma_{\rm sat}(N)\ge12(N+1)$.

\emph{(iii)} For $i\in\{0,\ldots,N-1\}$, we always have $\mu_i\ge0$, where the equality holds whenever step $i$ of $h^*$ is free in the sense of Definition~\ref{def:hh}. For $i\in\{0,\ldots,N-2\}$, we have
\begin{equation}\label{eq:cap-mult}
 (1+2\operatorname{cap}'(D_{i+1}^*))\mu_i
 =2(z_{i+1}-r_i-r_i^2)\ge0.
\end{equation}
For every $h\in\R_{\ge0}^N$, it further holds that
\begin{equation}\label{eq:hh-support}
 \sum_{i=0}^{N-1}\frac{h_i^2}{D_{i+1}}-\nu(h^*)-z_0(D_0-D_0^*)
 \ge\sum_{i=0}^{N-1}\left(\frac{w_i^2}{D_{i+1}}-\mu_i(h_i-\operatorname{cap}(D_{i+1}))\right).
\end{equation}

\emph{(iv)} For $\gamma_0\in[0,\gamma_{\rm sat}(N)]$,~\eqref{eq:case-i} has a unique solution $b\in[0,\tfrac32]$, with $b=\tfrac32$ if and only if $\gamma_0=\gamma_{\rm sat}(N)$. For $\gamma_0\in(\gamma_{\rm sat}(N),\infty)$,~\eqref{eq:case-i} has no solution in $[0,\tfrac32]$.

\emph{(v)} Choose $b$ by~\eqref{eq:case-i} if $\gamma_0\in[0,\gamma_{\rm sat}(N)]$ and set $b=\tfrac32$ otherwise. For every pure HH schedule $h$ of length $N$, we always have
\begin{equation}\label{eq:hh-compare}
 \frac{\gamma_0}{D_0^*}+\nu(h^*)\le\frac{\gamma_0}{D_0}+\nu(h).
\end{equation}

\emph{(vi)} In Definition~\ref{def:schedule}(iii), the number $s$ of PD joins and the suffix length $q$ satisfy
\begin{equation}\label{eq:block-number}
 \frac{N}{32P^\rho}\le s\le\frac{N}{16P^\rho}\qquad \text{and} \qquad q\ge\frac N2\ge s.
\end{equation}
\end{lemma}
\begin{proof}
See Appendix~\ref{app:hh}.
\end{proof}

In case~(i) of Definition~\ref{def:schedule}, we choose the entire HH chain by solving~\eqref{eq:case-i} for its last step $b$. By Theorem~\ref{thm:cert},~\eqref{eq:normal}, and~\eqref{eq:hh-compare} in Lemma~\ref{lem:hh-rec}(v), $h^*(b)$ minimizes $\D_N(h)$ over all pure HH schedules.

In case~(ii) of Definition~\ref{def:schedule}, $T_N$ minimizes $\D_N(h)$ over pure HH schedules and is capped at every step by Lemma~\ref{lem:hh-rec}(ii) and~(v). Starting from $T_N$, we therefore look beyond pure HH schedules by replacing an increasing number of initial steps with a PP chain and a PD step. The inequalities in~\eqref{eq:chain-test} accept each change only if it increases the total stepsize and decreases the upper bound~\eqref{eq:join-risk}.

In case~(iii) of Definition~\ref{def:schedule}, we use PD to increase the total normalized stepsize while keeping a long HH suffix. By Lemma~\ref{lem:tree} and~\eqref{eq:pd-join}, prepending $\mathcal B(\tau,K_0)$ by PD adds at least $\tfrac{\tau}{3}$ to the total normalized stepsize in at most $8\tau^\rho$ iterations. The suffix $B$ has length at least $\tfrac N2$ by Lemma~\ref{lem:hh-rec}(vi).%Figure~\ref{fig:large} illustrates cases~(ii) and~(iii).

In Figure~\ref{fig:large}, the left column illustrates case~(ii) of Definition~\ref{def:schedule}. The test in~\eqref{eq:chain-test} selects $j=11$, so $h=\operatorname{ConPD}(\Pi_{11},T_{21})$ has ten PP steps, one PD step, and $21$ capped HH steps. The middle and right columns illustrate case~(iii). In the middle column,~\eqref{eq:case-iii} gives $s=3$ with block lengths $23$, $15$, and $8$, so the PD steps occur at $k=23,39,48$. In the right column, $s=1$ and $|A_1|=483$. In both columns, the PD joins precede the linearly decreasing suffix in~\eqref{eq:linear-tail}, with $q=951$ and $q=3612$, respectively. All three columns of Figure~\ref{fig:hh} illustrate case~(i) of Definition~\ref{def:schedule}. In each column,~\eqref{eq:case-i} determines the last step $b$, and~\eqref{eq:hh-rec} determines the preceding steps. From left to right, the number of capped steps increases from $0$ to $51$ to $3224$. By Lemma~\ref{lem:hh-rec}(ii), these steps form a prefix followed by free steps. Only the first two columns satisfy $\gamma_0\in[0,\tfrac{29N}{7}]$, the range of the global optimality guarantee in Theorem~\ref{thm:exact}.

\subsection{Convergence and iteration complexity}

We now bound $\D_N(h)$ for the stepsize schedule described in Definition~\ref{def:schedule} and show that it achieves an iteration complexity result matching~\eqref{eq:lower} up to a universal constant factor.

\begin{theorem}[Order-optimal iteration complexity]\label{thm:upper}
Suppose Assumption~\ref{ass:oracle} holds. Let $h$ be the normalized stepsize schedule in Definition~\ref{def:schedule} and let $\nu(h)$ be given by~\eqref{eq:hh} and~\eqref{eq:pd-state}. There exists a universal constant $C>0$ such that
\begin{equation}\label{eq:upper-risk}
  \D_N(h) \le \frac{\sigma^2}{2L}\left(\frac{\gamma_0}{D_0(h)} + \nu(h)\right)
  \le C\left(
    \frac{LR^2}{N^{\frac{1}{\rho}}}
    + \left(\frac{L^\rho R^2 \sigma^{2(1-\rho)}}{N}\right)^{\frac{1}{2-\rho}}
    + \frac{R\sigma}{\sqrt{N}}
  \right).
\end{equation}
Let $N_\epsilon$ be the smallest iteration horizon for which Definition~\ref{def:schedule} guarantees $\D_N(h)\le\epsilon$. For $\epsilon\in\left(0,\tfrac{LR^2}{4}\right]$, we have
\begin{equation}\label{eq:upper-comp}
  N_\epsilon = \Theta\!\left(
    \left(\frac{LR^2}{\epsilon}\right)^\rho
    + \left(\frac{LR^2}{\epsilon}\right)^\rho \left(\frac{R\sigma}{\epsilon}\right)^{2(1-\rho)}
    + \left(\frac{R\sigma}{\epsilon}\right)^2
  \right).
\end{equation}
\end{theorem}

\begin{proof}
Definition~\ref{def:schedule} uses HH alone in case~(i) and one PD join with a possibly empty HH chain in case~(ii). Case~(iii) applies $s$ PD joins to the suffix in~\eqref{eq:linear-tail}, which satisfies~\eqref{eq:pure-hh} by~\eqref{eq:cap} since all its steps lie in $(0,1]$. Thus~\eqref{eq:join-risk} and~\eqref{eq:normal} give the first inequality in~\eqref{eq:upper-risk} in all three cases.

Throughout this proof, $h$ denotes the schedule selected by Definition~\ref{def:schedule}. In cases~(i) and~(ii), we compare $h$ with a linearly decreasing schedule via the HH chain $h^*(b)$ of length $N$, with $b$ chosen as in Lemma~\ref{lem:hh-rec}(v). For $q\in\mathbb N$, let $B=(1,\tfrac{q-1}{q},\ldots,\tfrac1q)$. And then for every $a\in[0,1]$, $aB$ is a pure HH schedule satisfying
\begin{equation}\label{eq:linear-estimate}
 D_0(aB)=1+a(q+1)\qquad \text{and} \qquad \nu(aB)\le a.
\end{equation}
Indeed, every step of $aB$ lies in $[0,1]$ and hence satisfies~\eqref{eq:pure-hh} by~\eqref{eq:cap}. Summing the steps in~\eqref{eq:suffix} gives $D_0(aB)=1+a(q+1)$ and $D_{q-j+1}(aB)=1+\tfrac{aj(j-1)}{q}$ for $j\in\{1,\ldots,q\}$. Thus,~\eqref{eq:hh} leads to
\begin{equation*}
 \nu(aB)=\sum_{j=1}^q\frac{a^2B_{q-j}^2}{D_{q-j+1}(aB)}
 =\sum_{j=1}^q\frac{a^2j^2}{q^2+aqj(j-1)}
 \le\sum_{j=1}^q\frac aq=a,
\end{equation*}
where the inequality follows from $aj^2=aj(j-1)+aj\le aj(j-1)+q$.

Now we consider the following two scenarios.

\emph{Cases (i) and (ii).} In case~(i), Definition~\ref{def:schedule} selects $h=h^*(b)$, where $b$ solves~\eqref{eq:case-i}. In case~(ii), $b=\tfrac32$ by Lemma~\ref{lem:hh-rec}(iv)--(v). Since $\Pi_1=\emptyset$ by~\eqref{eq:chain-def}, the first candidate in~\eqref{eq:chain-candidates} satisfies
\begin{equation*}
 h^{(1)}=\operatorname{ConPD}(\emptyset,T_{N-1})
 =(\operatorname{cap}(D_0(T_{N-1})))\mathbin\|T_{N-1}
 =T_N=h^*(b),
\end{equation*}
by~\eqref{eq:pd-join},~\eqref{eq:cap}, and Lemma~\ref{lem:hh-rec}(ii). If Definition~\ref{def:schedule}(ii) selects $h=h^{(j)}$, then~\eqref{eq:chain-test} holds for all indices in $\{1,\ldots,j-1\}$. This gives the first inequality in~\eqref{eq:short-estimate}, which is an equality in case~(i). In both cases, we set $q=N$ and $a=\min\{1,\sqrt{\tfrac{\gamma_0}{N}}\}$. Comparing $h^*(b)$ with the pure HH schedule $aB$ by~\eqref{eq:hh-compare} and applying~\eqref{eq:linear-estimate} gives
\begin{equation}\label{eq:short-estimate}
\begin{aligned}
 \frac{\gamma_0}{D_0(h)}+\nu(h)
 &\le\frac{\gamma_0}{D_0(h^*(b))}+\nu(h^*(b))
 \le\frac{\gamma_0}{D_0(aB)}+\nu(aB)\\
 &\le\frac{\gamma_0}{1+a(N+1)}+a
 \le\begin{cases}
 2\sqrt{\tfrac{\gamma_0}{N}},& \text{if } \gamma_0\in[0,N],\\
 \tfrac{2\gamma_0}{N},& \text{if } \gamma_0\in(N,\infty).
 \end{cases}
\end{aligned}
\end{equation}
For $\gamma_0\in(N,\infty)$, $P^{1-\rho}\in[0,2]$ gives $\tfrac{2\gamma_0}{N}\le\tfrac{4\gamma_0}{NP^{1-\rho}}$.

\emph{Case (iii).} By~\eqref{eq:linear-estimate} with $a=1$, the suffix $B$ in~\eqref{eq:linear-tail} satisfies $D_0(B)=q+2$ and $\nu(B)\le1$.

At the $i$th update in~\eqref{eq:assemble}, let $A=A_{s-i+1}$ and let $u,w$ denote $D_0$ before and after the update. By~\eqref{eq:tree-bounds} in Lemma~\ref{lem:tree} and~\eqref{eq:case-iii},
\begin{equation}\label{eq:block-range}
 \frac{Pi}{3s}\le p(A)\le1+\frac{Pi}{s},\qquad q(A)\le256.
\end{equation}
By~\eqref{eq:pd-join}, $w-u=2(p(A)-1+\beta_{p(A)}(u))\ge2p(A)$. Summing over the first $i$ updates and using~\eqref{eq:block-number} in Lemma~\ref{lem:hh-rec}(vi) gives
\begin{equation}\label{eq:prefix-growth}
 u\ge s,\qquad w\ge q+2+\frac{2P}{3s}\sum_{j=1}^i j
 \ge s+\frac{Pi^2}{3s}.
\end{equation}
At $i=s$,~\eqref{eq:prefix-growth} gives $D_0(h)=w\ge\tfrac{sP}{3}$. Since $\beta_{p(A)}(u)=1+p(A)\sqrt{\tfrac{u}{w}}$ by~\eqref{eq:pd-join} and~\eqref{eq:pd-state}, the increase in $\nu$ in~\eqref{eq:pd-state} satisfies
\begin{equation*}
 \frac{p(A)^2q(A)}{w}+\frac{\beta_{p(A)}(u)^2}{u}
 \le \frac{2}{u}+\frac{(q(A)+2)p(A)^2}{w}
 \le \frac{2}{s}+258\left(\frac{2}{s}+\frac{6P}{s}\right)
 =O\left(\frac{P}{s}\right),
\end{equation*}
by~\eqref{eq:block-range},~\eqref{eq:prefix-growth}, and $(1+t)^2\le2+2t^2$. Summing over $i$ yields $\nu(h)=O(P)$. Thus~\eqref{eq:block-number} gives
\begin{equation}\label{eq:P-tradeoff}
 \frac{\gamma_0}{D_0(h)}+\nu(h)
 \le\frac{3\gamma_0}{sP}+O(P)
 =O\left(\frac{\gamma_0}{NP^{1-\rho}}+P\right).
\end{equation}

For $\gamma_0\in(0,\infty)$,~\eqref{eq:P-def} gives $P\le(\tfrac{\gamma_0}{N})^{\frac{1}{2-\rho}}$ and
\begin{equation*}
 \frac{\gamma_0}{NP^{1-\rho}}=\max\left\{
 16^{\frac{1-\rho}{\rho}}\frac{\gamma_0}{N^{\frac1\rho}},
 \left(\frac{\gamma_0}{N}\right)^{\frac1{2-\rho}}\right\}.
\end{equation*}
Substituting into~\eqref{eq:short-estimate} and~\eqref{eq:P-tradeoff} and multiplying by $\tfrac{\sigma^2}{2L}$ proves~\eqref{eq:upper-risk} by~\eqref{eq:normal}. For $\gamma_0=0$,~\eqref{eq:short-estimate} gives zero.

We now prove~\eqref{eq:upper-comp}. Requiring each of the three terms in parentheses in~\eqref{eq:upper-risk} to be at most $\tfrac{\epsilon}{3C}$ gives the upper bound in~\eqref{eq:upper-comp}. The lower bound follows from~\eqref{eq:lower} since $N_\epsilon\ge N_\epsilon^{\mathrm{opt}}$ by~\eqref{eq:optimal-calls}.
\end{proof}

% For $\epsilon\in(0,\tfrac{LR^2}{4}]$, comparing the three quantities in~\eqref{eq:upper-comp} gives
% \begin{equation*}
%  \renewcommand{\arraystretch}{1.5}
%  N_\epsilon=
%  \begin{cases}
%  \Theta\!\left(\left(\tfrac{LR^2}{\epsilon}\right)^\rho\right),
%      & \text{if } \sigma\in(0,\tfrac{\epsilon}{R}],\\
%  \Theta\!\left(\left(\tfrac{LR^2}{\epsilon}\right)^\rho
%        \left(\tfrac{R\sigma}{\epsilon}\right)^{2(1-\rho)}\right),
%      & \text{if } \sigma\in(\tfrac{\epsilon}{R},\sqrt{L\epsilon}),\\
%  \Theta\!\left(\left(\tfrac{R\sigma}{\epsilon}\right)^2\right),
%      & \text{if } \sigma\in[\sqrt{L\epsilon},\infty).
%  \end{cases}
% \end{equation*}

\subsection{Exact finite-horizon global optimality}

We now prove that our schedule uniquely minimizes the worst-case terminal error in every fixed dimension for $\gamma_0\in[0,\tfrac{29N}{7}]$.

\begin{theorem}[Global optimality]\label{thm:exact}
Under Assumption~\ref{ass:oracle}, for every $N\in\mathbb N$ and $\gamma_0\in[0,\tfrac{29N}{7}]$, Definition~\ref{def:schedule} selects case~(i). For each fixed dimension $d\in\mathbb N$, the resulting schedule $h^*$ uniquely attains the infimum of $\D_{N,d}(\cdot)$ defined in~\eqref{eq:risk} over all predetermined nonnegative schedules, leading to
\begin{equation*}
 \inf_{h\in\R_{\ge0}^N}\D_{N,d}(h)=\D_{N,d}(h^*)=\frac{\sigma^2}{2L}\left(
 \frac{\gamma_0}{D_0(h^*)}+\sum_{i=0}^{N-1}\frac{(h_i^*)^2}{D_{i+1}(h^*)}\right).
\end{equation*}
\end{theorem}
\begin{proof}
See Appendix~\ref{app:exact}.
\end{proof}

\begin{remark}
Theorem~\ref{thm:exact} extends the global optimality guarantee in~\cite{grimmer2026exact} to a larger range of $\gamma_0$ and to every dimension. The earlier result in~\cite{grimmer2026exact} applies to $\gamma_0\in[0,\tfrac{3\sqrt3}{2}\sqrt N]$ and $d\in\mathbb N\cap[N+1,\infty)$. In such range of $\gamma_0$, the two schedules coincide by uniqueness and lie in $[0,\tfrac32]^N$.
In case~(i) of Definition~\ref{def:schedule}, the restriction $b\in[0,\tfrac32)$ applies only to the last step $h_{N-1}^*$. By~\eqref{eq:cap} and~\eqref{eq:hh-rec}, earlier steps lie in $[0,2)$ and can exceed $\tfrac32$. For example, at $N=4096$ and $\gamma_0=\tfrac{29N}{7}$, the globally optimal schedule has $h_0^*\approx1.99976$ (see Figure~\ref{fig:hh}).
The upper endpoint $\tfrac{29N}{7}$ in the range of $\gamma_0$ in Theorem~\ref{thm:exact} grows linearly with $N$. Thus, for fixed $L$, $R$, and $\sigma$, our schedule uniquely minimizes $\D_{N,d}$ for all sufficiently large horizons, namely $N\in\mathbb N\cap[\tfrac{7\gamma_0}{29},\infty)$.
\end{remark}

\section{Conclusion}\label{sec:conclusion}

% Under Assumption~\ref{ass:oracle}, the lower bound~\eqref{eq:lower} and the matching upper bound~\eqref{eq:upper-comp} determine, up to universal constants, the optimal iteration complexity of the SG method~\eqref{eq:sgd} over all nonnegative predetermined stepsize schedules.
We determined, up to universal constant factors, how many iterations the stochastic gradient method needs to reach a prescribed expected function error at the last iterate. For smooth convex objectives and conditionally unbiased gradient estimates with bounded conditional variance, we proved a worst-case lower bound for every predetermined nonnegative stepsize schedule and constructed a schedule that matches it in order.

The benefit of large steps depends on the noise level. When the noise is sufficiently small relative to the target accuracy, taking large steps early allows our schedule to match the optimal iteration complexity of deterministic gradient descent up to a constant factor. This improvement requires some stepsizes larger than $\tfrac{2}{L}$, where $L$ is the Lipschitz constant of the gradient. Our bounds quantify how the advantage of large steps diminishes as the noise increases.

Let $R$ bound the initial distance to a minimizer and let $\sigma^2>0$ bound the conditional variance of the gradient estimates. For every horizon $N$ such that $\gamma_0:=(\tfrac{LR}{\sigma})^2\in[0,\tfrac{29N}{7}]$, our schedule uniquely minimizes the worst-case expected function error at the last iterate among all nonnegative predetermined schedules in every fixed dimension.

% For $\epsilon\in(0,\tfrac{LR^2}{4}]$ and $\sigma\in(0,\tfrac{\epsilon}{R}]$, Corollary~\ref{cor:bounded-steps} gives an optimal iteration complexity of $\Theta(\tfrac{LR^2}{\epsilon})$ for schedules $h\in[0,2]^N$. Matching the order $(\tfrac{LR^2}{\epsilon})^\rho$ in~\eqref{eq:lower} therefore requires at least one step with $h_k\in(2,\infty)$. The predetermined schedule we construct in Definition~\ref{def:schedule} allows such steps and attains the order in~\eqref{eq:lower} for every $\sigma\in(0,\infty)$ by Theorem~\ref{thm:upper}.

% For $\gamma_0\in[0,\tfrac{29N}{7}]$, the same schedule uniquely minimizes the worst-case terminal error $\D_{N,d}$ in every fixed dimension $d\in\mathbb N$ by Theorem~\ref{thm:exact}.

\section*{Acknowledgments}
We thank Benjamin Grimmer for helpful discussions. We solved performance estimation problems~(PEPs) numerically using the stochastic PEP framework of~\cite{rubbens2025computer}. The numerical solutions guided our search for stepsize schedules, worst-case instances, and dual certificates. Drawing on the AI-assisted workflow described in~\cite{kim2026domain}, we used OpenAI's ChatGPT~6.2 Astra to identify patterns in these solutions and verify algebraic derivations. The authors take full responsibility for all content in the manuscript.

\bibliographystyle{plainurl}
\bibliography{references}

\appendix
\section{Proof of Lemma~\ref{lem:tree}}\label{app:blocks}

\begin{proof}
We use $p$ and $q$ from~\eqref{eq:pq}, the chains $\Pi_j$ from~\eqref{eq:chain-def}, and the recursion in Definition~\ref{def:tree} with $(m_0,K_0)=(256,8)$ as in~\eqref{eq:tree-parameters}.

\paragraph{Bounds on $p(\Pi_j)$ and $q(\Pi_j)$}
For $(\tau,\eta)\in(0,\infty)^2$, $\tau+\eta$ and $\tau\eta$ increase in each argument, so $\Phi$ in Definition~\ref{def:pp} does as well. For $t\in(0,\infty)$,
\begin{equation}\label{eq:phi-scale}
 \Phi(t\tau,t\eta)=\frac{t(\tau+\eta)+t\sqrt{(\tau+\eta)^2+4\tau\eta}}{2}=t\Phi(\tau,\eta).
\end{equation}
Since $p(\Pi_r)\ge1$ by~\eqref{eq:pq},~\eqref{eq:chain-def} and~\eqref{eq:pp-state} give
\begin{equation*}
 p(\Pi_{r+1})=\Phi(1,p(\Pi_r))
 \le\Phi(p(\Pi_r),p(\Pi_r))=(1+\sqrt2)p(\Pi_r).
\end{equation*}
By~\eqref{eq:pp-join}, $p(\Pi_{r+1})>p(\Pi_r)$ and hence
\begin{equation}\label{eq:chain-increment}
 \sqrt2\le p(\Pi_{r+1})-p(\Pi_r)=1+\frac{p(\Pi_r)}{p(\Pi_{r+1})}<2.
\end{equation}
Since $p(\Pi_1)=1$,~\eqref{eq:chain-increment} gives $p(\Pi_r)\ge1+(r-1)\sqrt2\ge r$. For $\tau\in[1,\infty)$, the sum defining $j$ in~\eqref{eq:chain-stop} of Definition~\ref{def:tree}(i) therefore gives
\begin{equation}\label{eq:chain-bracket}
 j=\max\{r\in\mathbb N:p(\Pi_r)\le \tau\},\qquad
 p(\Pi_j)\le \tau<p(\Pi_{j+1})<p(\Pi_j)+2,
\end{equation}
where the last inequality follows from~\eqref{eq:chain-increment}.

For $\Pi_{r+1}=\operatorname{ConPP}(\emptyset,\Pi_r)$,~\eqref{eq:pp-state} and~\eqref{eq:chain-increment} give
\begin{equation*}
 q(\Pi_{r+1})-q(\Pi_r)
 =\left(\frac{p(\Pi_{r+1})-p(\Pi_r)}{p(\Pi_r)}\right)^2
 =\left(\frac1{p(\Pi_r)}+\frac1{p(\Pi_{r+1})}\right)^2
 \le\frac4{r^2}.
\end{equation*}
Since $q(\Pi_1)=0$,
\begin{equation}\label{eq:chain-q}
 q(\Pi_j)\le4\sum_{r=1}^{j-1}\frac1{r^2}
 \le4\left(1+\frac14+\frac19+\int_3^\infty\frac{dt}{t^2}\right)<7.
\end{equation}

\paragraph{Bounds on $p(\mathcal B(\tau,v))$}
Suppose $(\tau,v)\in[(1+\sqrt2)m_0,\infty)\times(0,1)$ as in Definition~\ref{def:tree}(iii). By~\eqref{eq:tree-parameters} and~\eqref{eq:tree-sequence}, $4K_0=32$ and $m_{32}=\tau$. For $d\in\mathbb N\cap[32,\infty)$, iterating~\eqref{eq:tree-sequence} gives
\begin{equation}\label{eq:tree-ratios}
 m_d=m_{32}\prod_{j=32}^{d-1}\frac{j-1}{j+1}
 =\tau\frac{31}{d-1}\frac{32}{d}.
\end{equation}
For the rest of the proof, write $b_d:=\tfrac{m_d}{d}$. By~\eqref{eq:tree-sequence},
\begin{equation*}
 (b_d+m_{d+1})m_d+b_dm_{d+1}
 =\left(\frac1d+\frac{d-1}{d+1}\left(1+\frac1d\right)\right)m_d^2=m_d^2.
\end{equation*}
Since $m_d>0$, Definition~\ref{def:pp} gives
\begin{equation}\label{eq:tree-phi}
 \Phi(b_d,m_{d+1})=m_d.
\end{equation}
By~\eqref{eq:tree-ratios}, $b_d\to0$, so~\eqref{eq:tree-join} reaches a first index $d$ with $b_d\in(0,m_0)$. At that index $d$, either $d=32$ and $m_d=\tau$, or $b_{d-1}\ge m_0$ and~\eqref{eq:tree-sequence} gives $m_d=\tfrac{(d-2)(d-1)}{d}b_{d-1}\ge m_0$. Thus $m_d\ge1$, and~\eqref{eq:chain-bracket} gives $p(\Pi_j)\le m_d<p(\Pi_{j+1})$ for $A_d=\Pi_j$. Moreover, by~\eqref{eq:tree-parameters} and~\eqref{eq:tree-ratios},
\begin{align*}
 \tau\in[(1+\sqrt2)m_0,\infty)&\ \Longrightarrow\ 256\le(\sqrt2-1)\tau<\tau
 &&\text{in~\eqref{eq:tree-split}},\\
 b_d\in[m_0,\infty)&\ \Longrightarrow\ 256\le b_d\le\tfrac{\tau}{32}
 &&\text{in~\eqref{eq:tree-join}}.
\end{align*}
Since $\tfrac1{32}<\sqrt2-1<1$, repeated application of~\eqref{eq:tree-split} and~\eqref{eq:tree-join} reduces $\mathcal B(\tau,v)$ to finitely many PP compositions of the chains in~\eqref{eq:chain-def}. Thus $\mathcal B(\tau,v)$ is primitive by Definition~\ref{def:pp}.

For $\tau\in[1,\infty)$, let $\Pi_j$ be the longest chain in Definition~\ref{def:chain} with $p(\Pi_j)\le \tau$, as in~\eqref{eq:chain-stop}. By~\eqref{eq:chain-bracket} and $p(\Pi_j)\ge1$,
\begin{equation}\label{eq:chain-p}
\begin{aligned}
 &\frac{\tau}{3}\le p(\Pi_j)\le\tau
 &&\forall\tau\in[1,\infty),\\
 &p(\Pi_j)>\tau-2\ge0.99\tau
 &&\forall\tau\in[256,\infty).
\end{aligned}
\end{equation}
For $(\tau,\eta)\in[256,\infty)^2$, suppose $(p(B),p(C))\in[0.99\tau,\tau]\times[0.99\eta,\eta]$. By~\eqref{eq:pp-state},~\eqref{eq:phi-scale}, and monotonicity of $\Phi$,
\begin{equation*}
 0.99\Phi(\tau,\eta)=\Phi(0.99\tau,0.99\eta)
 \le p(\operatorname{ConPP}(B,C))=\Phi(p(B),p(C))\le\Phi(\tau,\eta).
\end{equation*}
For~\eqref{eq:tree-split}, $\Phi((\sqrt2-1)\tau,(\sqrt2-1)\tau)=(\sqrt2-1)\tau\Phi(1,1)=\tau$.
If $b_d\in[m_0,\infty)$ in~\eqref{eq:tree-join}, then~\eqref{eq:tree-sequence} and~\eqref{eq:tree-phi} give
$m_{d+1}=\tfrac{d-1}{d+1}d b_d\ge\tfrac d2 b_d\ge256$ and $\Phi(b_d,m_{d+1})=m_d$. Induction on~\eqref{eq:tree-split} and~\eqref{eq:tree-join}, starting from~\eqref{eq:chain-p}, gives
\begin{equation}\label{eq:tree-p-propagate}
 0.99\tau\le p(\mathcal B(\tau,v))\le \tau,\qquad
 0.99m_d\le p(A_d)\le m_d
\end{equation}
for $\tau\in[256,\infty)$ and $m_d\in[256,\infty)$, respectively. For $\tau\in[1,256)$,~\eqref{eq:chain-stop} and~\eqref{eq:chain-p} give $\tfrac{\tau}{3}\le p(\mathcal B(\tau,v))=p(\Pi_j)\le \tau$.

\paragraph{Bounds on $q(A)$ and $|A|+1$}
For $(\tau,v)\in[1,\infty)\times[\tfrac12,\infty)$, let $A=\mathcal B(\tau,v)$ and take $\rho$ from~\eqref{eq:silver}. We prove by induction on Definition~\ref{def:tree} that
\begin{equation}\label{eq:tree-induction}
 q(A)\le32v,\qquad |A|+1\le(3+10v^{-\frac13})\tau^\rho.
\end{equation}
In case~(i) of Definition~\ref{def:tree}, $A=\Pi_j$ with $j$ given by~\eqref{eq:chain-stop}. By~\eqref{eq:chain-def},~\eqref{eq:chain-increment}, and~\eqref{eq:chain-q},
\begin{equation*}
 q(A)<7<32v,\qquad |A|+1=j\le1+\frac{\tau-1}{\sqrt2}\le3\tau^\rho.
\end{equation*}
The last inequality follows by concavity of $3\tau^\rho$ and the endpoint bounds $1\le3$ and $1+\tfrac{256(1+\sqrt2)-1}{\sqrt2}<438<6\cdot256^\rho$ by~\eqref{eq:silver}.

For $A=\operatorname{ConPP}(B,C)$,~\eqref{eq:pp-join}--\eqref{eq:pp-state} give
$|A|+1=(|B|+1)+(|C|+1)$ and
\begin{equation}\label{eq:tree-pp}
 q(A)-q(C)=\left(\frac{p(B)}{p(A)}\right)^2q(B)
 +\left(\frac{p(B)}{p(A)}+\frac1{p(C)}\right)^2.
\end{equation}
In case~(ii) of Definition~\ref{def:tree},~\eqref{eq:tree-split} gives $A=\operatorname{ConPP}(B,C)$ with
\begin{equation*}
 B=\mathcal B\!\left((\sqrt2-1)\tau,\tfrac{8v}{3}\right),\qquad
 C=\mathcal B\!\left((\sqrt2-1)\tau,\tfrac v2\right).
\end{equation*}
Since $v\ge1$, $(\tfrac{8v}{3},\tfrac v2)\in[\tfrac12,\infty)^2$. By~\eqref{eq:tree-p-propagate},
\begin{equation*}
 \frac{p(B)}{p(A)}\le\frac{\sqrt2-1}{0.99},\qquad
 \frac{p(B)}{p(A)}+\frac1{p(C)}\le\frac{\sqrt2-1+256^{-1}}{0.99}<\frac12.
\end{equation*}
By~\eqref{eq:tree-pp}, \eqref{eq:tree-induction} applied to $B$ and $C$, and $2(\sqrt2-1)^\rho=1$ from~\eqref{eq:silver},
\begin{align*}
 q(A)&\le32v\left(\frac{8(\sqrt2-1)^2}{3(0.99)^2}+\frac12\right)+\frac14\le32v,\\
 |A|+1&\le\left(3+10v^{-\frac13}\frac{\sqrt[3]{\tfrac38}+\sqrt[3]2}{2}\right)\tau^\rho
 \le(3+10v^{-\frac13})\tau^\rho.
\end{align*}

Here $\tfrac{8(\sqrt2-1)^2}{3(0.99)^2}+\tfrac12<0.97$ and $v\ge1$, while $\sqrt[3]{\tfrac38}<0.73$ and $\sqrt[3]2<1.26$.

In case~(iii) of Definition~\ref{def:tree}, we prove by backward induction in~\eqref{eq:tree-join} that
\begin{equation}\label{eq:tree-right}
 q(A_d)\le7+\frac{260}{(0.99)^2(d-1)},\qquad
 |A_d|+1\le6.15d b_d^\rho.
\end{equation}
If $b_d\in(0,m_0)$, then~\eqref{eq:tree-join} and~\eqref{eq:chain-bracket} give $A_d=\Pi_j$ with $p(\Pi_j)\le m_d<p(\Pi_{j+1})$. By~\eqref{eq:chain-increment},~\eqref{eq:chain-q}, and $256^{1-\rho}<6.15$,
\begin{equation*}
 q(A_d)<7,\qquad |A_d|+1=j\le p(\Pi_j)\le m_d=d b_d<6.15d b_d^\rho.
\end{equation*}
If $b_d\in[m_0,\infty)$, let $B=\mathcal B(b_d,8)$ as in~\eqref{eq:tree-join}. By~\eqref{eq:tree-induction} and~\eqref{eq:tree-p-propagate}, since $m_{d+1}\ge\tfrac d2 b_d$,
\begin{equation*}
 q(B)\le256,\quad |B|+1\le8b_d^\rho,\quad
 \frac{p(B)}{p(A_d)}\le\frac1{0.99d},\quad
 \frac1{p(A_{d+1})}\le\frac{2}{0.99d m_0}.
\end{equation*}
By~\eqref{eq:tree-pp} and~\eqref{eq:tree-right} at $d+1$,
\begin{equation*}
 q(A_d)\le q(A_{d+1})+\frac{256+(1+\tfrac{2}{m_0})^2}{(0.99)^2d^2}
 \le 7+\frac{260}{(0.99)^2}\left(\frac1d+\frac1{d(d-1)}\right)
 =7+\frac{260}{(0.99)^2(d-1)}.
\end{equation*}
By~\eqref{eq:tree-sequence}, $\tfrac{b_{d+1}}{b_d}=\tfrac{d(d-1)}{(d+1)^2}$. Since $(d-1)(d+1)\le d^2$ and $3\rho-1>1$ by~\eqref{eq:silver}, Bernoulli's inequality yields
\begin{equation*}
 \frac{(d+1)b_{d+1}^\rho}{d b_d^\rho}
 \le\left(1+\frac1d\right)^{1-3\rho}
 \le\frac{d}{d+3\rho-1}\le1-\frac{8}{6.15d},
\end{equation*}
where the last step uses $8(\tfrac1{3\rho-1}+\tfrac1d)\le8(\tfrac1{3\rho-1}+\tfrac1{32})<6.15$ by~\eqref{eq:silver}. Thus~\eqref{eq:tree-join} and~\eqref{eq:tree-right} at $d+1$ give
$|A_d|+1\le8b_d^\rho+6.15(d+1)b_{d+1}^\rho\le6.15d b_d^\rho$.

At $d=32$,~\eqref{eq:tree-sequence}--\eqref{eq:tree-join} give $A_{32}=A$ and $b_{32}=\tfrac{\tau}{32}$. In case~(iii), the range $v\in[\tfrac12,\infty)$ in~\eqref{eq:tree-induction} reduces to $v\in[\tfrac12,1)$. Substituting into~\eqref{eq:tree-right} and using $\rho>0.786$ from~\eqref{eq:silver} leads to
\begin{equation*}
 q(A)\le7+\tfrac{260}{(0.99)^2\cdot31}<16\le32v\ \ \text{and} \ \ 
 |A|+1\le 6.15\cdot32\left(\tfrac{\tau}{32}\right)^\rho \le6.15\cdot32^{1-\rho}\tau^\rho<13\tau^\rho\le(3+10v^{-\frac13})\tau^\rho,
\end{equation*}
This completes the induction. For $v=K_0=8$ by~\eqref{eq:tree-parameters},~\eqref{eq:tree-induction} gives $q(A)\le256$ and $|A|+1\le8\tau^\rho$. By~\eqref{eq:pp-join}, each step satisfies $s=1+\tfrac{p(B)p(C)}{\Phi(p(B),p(C))}>1$, so $|A|+1\le p(A)\le \tau$ by~\eqref{eq:pq},~\eqref{eq:chain-p}, and~\eqref{eq:tree-p-propagate}. This proves~\eqref{eq:tree-bounds}.
\end{proof}

\section{Proof of Lemma~\ref{lem:hh-rec}}\label{app:hh}

\begin{proof}[Proof of Lemma~\ref{lem:hh-rec}]
We prove parts~(ii)--(vi) first, then use parts~(ii), (iv), and~(vi) to prove~(i). 

\emph{(ii)} For $u\in[1,\infty)$, let $t=\operatorname{cap}(u)$. By~\eqref{eq:cap}, we have $t\in[\tfrac32,2)$ and $\sqrt{1+\tfrac8u}=\tfrac2{t-1}-1$. Squaring and rearranging gives
\begin{equation}\label{eq:cap-algebra}
 u(2-t)=2(t-1)^2,\qquad
 t=2-\frac{2}{u+2t},\qquad \text{and} \qquad (t-1)^2=\frac{u}{u+2t}.
\end{equation}
Implicit differentiation of the first two identities in~\eqref{eq:cap-algebra} implies, respectively,
\begin{equation}\label{eq:cap-derivatives}
 \operatorname{cap}'(u)=\frac{2-t}{u+4(t-1)}
 =\frac{2}{(u+2t)^2-4}>0.
\end{equation}
Thus, $\operatorname{cap}(\cdot)$ is increasing, and the last expression in~\eqref{eq:cap-derivatives} decreases with $u$, proving concavity. The first expression gives $u\operatorname{cap}'(u)<2-t<t$, so $\tfrac{\operatorname{cap}(u)}u$ decreases.

For $i\in\{0,\ldots,N-2\}$, set $u=D_{i+1}^*$ and $t=\operatorname{cap}(u)$. If $z_{i+1}\ge0$ and $u\ge1$, then~\eqref{eq:hh-rec} and~\eqref{eq:cap-derivatives} result in
\begin{equation*}
 0\le y_i\le\frac tu,\qquad
 y_i+y_i^2\le z_{i+1},\qquad \text{and} \qquad
 z_i=y_i+\frac{z_{i+1}-y_i-y_i^2}{1+2\operatorname{cap}'(u)}\ge0.
\end{equation*}
Hence $h_i^*=uy_i\in[0,t]$ and $D_i^*=u+2h_i^*\ge1$. Since $z_{N-1}=h_{N-1}^*=b\in[0,\operatorname{cap}(1)]$ and $D_{N-1}^*=1+2b$, backward induction in~\eqref{eq:hh-rec} uniquely determines $h^*(b)$ satisfying~\eqref{eq:pure-hh}.

By~\eqref{eq:hh-rec}, step $i\in\{0,\ldots,N-2\}$ is capped if and only if $\tfrac tu\le\tfrac{\sqrt{1+4z_{i+1}}-1}{2}$, or equivalently,
\begin{equation}\label{eq:cap-test}
 z_{i+1}u^2\ge ut+t^2=2u+2-(2-t)^2>2u+1,
\end{equation}
where the equality follows from~\eqref{eq:cap-algebra}. If step $i$ is capped, then $h_i^*=t$, $y_i=\tfrac tu$, and $D_i^*=u+2t$ by~\eqref{eq:hh-rec}. By~\eqref{eq:cap-derivatives} and~\eqref{eq:cap-test},
\begin{equation*}
\frac{(D_i^*)^2}{1+2\operatorname{cap}'(u)}
 =(D_i^*)^2-4=u^2+4(ut+t^2-1)>u^2.
\end{equation*}
Since $z_{i+1}-\tfrac tu-\tfrac{t^2}{u^2}\ge0$ by~\eqref{eq:cap-test}, substituting into~\eqref{eq:hh-rec} gives
\begin{equation*}
\begin{aligned}
 z_i(D_i^*)^2-z_{i+1}u^2 &\ge\frac tu(u+2t)^2+u^2\left(z_{i+1}-\frac tu-\frac{t^2}{u^2}\right)-z_{i+1}u^2\\
&=3t^2+\frac{4t^3}{u} =t^2+2\left(\frac{t}{t-1}\right)^2,
\end{aligned}
\end{equation*}
where the last equality uses~\eqref{eq:cap-algebra}. For $t\in[\tfrac32,2]$,
\begin{equation*}
\frac{d}{dt}\left(t^2+2\left(\frac{t}{t-1}\right)^2\right)=2t\left(1-\frac{2}{(t-1)^3}\right)<0.
\end{equation*}
The minimum on this interval is $12$ at $t=2$, proving~\eqref{eq:cap-growth}.

If step $i\in\{1,\ldots,N-2\}$ is capped, then $D_i^*=u+2t<u+4$. By~\eqref{eq:cap-growth},
\begin{equation*}
z_i(D_i^*)^2\ge z_{i+1}u^2+12>2u+13>2D_i^*+2.
\end{equation*}
Thus step $i-1$ is capped by~\eqref{eq:cap-test} with $u=D_i^*$. Repeating this argument shows that all earlier steps are capped.

By Definition~\ref{def:hh-chain}, the last step is capped exactly when $b=\operatorname{cap}(1)=\tfrac32$. In this case $D_{N-1}^*=4$ and $z_{N-1}(D_{N-1}^*)^2=24>2D_{N-1}^*+2$. For $N\in\mathbb N\cap[2,\infty)$,~\eqref{eq:cap-test} therefore implies that step $N-2$ is capped. Hence every step of $T_N$ in Definition~\ref{def:schedule}(ii) is capped. Summing~\eqref{eq:cap-growth} and using~\eqref{eq:hh-threshold} gives
\begin{equation*}
\gamma_{\rm sat}(N)=z_0(D_0^*)^2
 \ge z_{N-1}(D_{N-1}^*)^2+12(N-1)=12(N+1).
\end{equation*}

\emph{(iii)} By Definition~\ref{def:hh-chain} and~\eqref{eq:hh-coeff}, $z_{N-1}=b=r_{N-1}$ and $\mu_{N-1}=0$. For $i\in\{0,\ldots,N-2\}$,~\eqref{eq:hh-rec} gives $r_i=y_i$ and
\begin{equation*}
 \mu_i=2(z_i-r_i)=\frac{2(z_{i+1}-r_i-r_i^2)}{1+2\operatorname{cap}'(D_{i+1}^*)}\ge0
\end{equation*}
by~\eqref{eq:cap-derivatives} and $y_i+y_i^2\le z_{i+1}$ from~\eqref{eq:hh-rec}, which proves~\eqref{eq:cap-mult}. If $h_i^*<\operatorname{cap}(D_{i+1}^*)$, then $r_i+r_i^2=z_{i+1}$ by~\eqref{eq:hh-rec}. Together with $\mu_{N-1}=0$, it gives $\mu_i=0$ at every free step.

By~\eqref{eq:hh-coeff}, for $i\in\{0,\ldots,N-1\}$, we always have
\begin{equation*}
 \frac{h_i^2}{D_{i+1}}-\frac{(h_i^*)^2}{D_{i+1}^*}-\frac{w_i^2}{D_{i+1}}
 =2r_i(h_i-h_i^*)-r_i^2(D_{i+1}-D_{i+1}^*).
\end{equation*}
For $i\in\{0,\ldots,N-2\}$,~\eqref{eq:cap-mult} gives
$z_{i+1}=z_i+r_i^2+\mu_i\operatorname{cap}'(D_{i+1}^*)$.
Since $\mu_i(h_i^*-\operatorname{cap}(D_{i+1}^*))=0$ and $2r_i=2z_i-\mu_i$,~\eqref{eq:suffix} and the concavity of $\operatorname{cap}(\cdot)$ give
\begin{align*}
 &2r_i(h_i-h_i^*)-r_i^2(D_{i+1}-D_{i+1}^*)\\
 &\quad=z_i(D_i-D_i^*)-z_{i+1}(D_{i+1}-D_{i+1}^*)
 -\mu_i\bigl(h_i-h_i^*-\operatorname{cap}'(D_{i+1}^*)(D_{i+1}-D_{i+1}^*)\bigr)\\
 &\quad\ge z_i(D_i-D_i^*)-z_{i+1}(D_{i+1}-D_{i+1}^*)
 -\mu_i\bigl(h_i-\operatorname{cap}(D_{i+1})\bigr).
\end{align*}
At $i=N-1$, $D_N=D_N^*=1$ and $2r_{N-1}(h_{N-1}-h_{N-1}^*)=z_{N-1}(D_{N-1}-D_{N-1}^*)$. Summing and using~\eqref{eq:hh} leads to
\begin{equation*}
 \sum_{i=0}^{N-1}\left(\frac{h_i^2-w_i^2}{D_{i+1}}+\mu_i\bigl(h_i-\operatorname{cap}(D_{i+1})\bigr)\right)
 \ge \nu(h^*)+z_0(D_0-D_0^*),
\end{equation*}
which is~\eqref{eq:hh-support}.

\emph{(iv)} If $w_i=0$ for all $i$,~\eqref{eq:hh-coeff} and~\eqref{eq:suffix} imply that
\begin{equation}\label{eq:hh-backward}
 D_{i+1}=D_{i+1}^*\ \Longrightarrow\
 h_i=r_iD_{i+1}=h_i^*\ \Longrightarrow\ D_i=D_i^*.
\end{equation}
Since $D_N=D_N^*=1$,~\eqref{eq:hh-backward} gives $h=h^*$ by backward induction. Thus, for every pure HH schedule $h\ne h^*$,~\eqref{eq:pure-hh},~\eqref{eq:hh}, and~\eqref{eq:hh-support} result in
\begin{equation}\label{eq:hh-strict}
 \nu(h)-\nu(h^*)-z_0(D_0-D_0^*)\ge\sum_{i=0}^{N-1}\frac{w_i^2}{D_{i+1}}>0.
\end{equation}
For $b'\in(b,\tfrac32]$, $h^*(b')\ne h^*(b)$ since their last steps differ. Both satisfy~\eqref{eq:pure-hh} by part~(ii). Sum~\eqref{eq:hh-strict} for $(h^*,h)=(h^*(b),h^*(b'))$ and $(h^*,h)=(h^*(b'),h^*(b))$ to obtain
\begin{equation*}
 \bigl(z_0(b')-z_0(b)\bigr)\bigl(D_0(h^*(b'))-D_0(h^*(b))\bigr)>0.
\end{equation*}
Hence $b\mapsto z_0(b)$ and $b\mapsto D_0(h^*(b))$ are injective. Both are continuous by~\eqref{eq:hh-rec} and~\eqref{eq:cap-derivatives}, hence strictly monotone on $[0,\tfrac32]$. Both are monotonically increasing since~\eqref{eq:hh-rec},~\eqref{eq:cap-derivatives}, and~\eqref{eq:suffix} give $z_0(b)\ge0=z_0(0)$ and $D_0(h^*(b))\ge1=D_0(h^*(0))$. By~\eqref{eq:hh-threshold}, $b\mapsto z_0(b)D_0(h^*(b))^2$ is therefore a continuous strictly increasing bijection from $[0,\tfrac32]$ onto $[0,\gamma_{\rm sat}(N)]$. By bijectivity,~\eqref{eq:case-i} has a unique solution for each $\gamma_0\in[0,\gamma_{\rm sat}(N)]$, with $b=\tfrac32$ exactly at $\gamma_0=\gamma_{\rm sat}(N)$. For $\gamma_0\in(\gamma_{\rm sat}(N),\infty)$,~\eqref{eq:case-i} has no solution in $[0,\tfrac32]$.

\emph{(v)} For a pure HH schedule $h$,~\eqref{eq:pure-hh} and part~(iii) give $\mu_i(h_i-\operatorname{cap}(D_{i+1}))\le0$. Therefore,~\eqref{eq:hh},~\eqref{eq:hh-support}, and convexity of $u\mapsto\tfrac1u$ on $(0,\infty)$ give
\begin{equation*}
 \frac{\gamma_0}{D_0}+\nu(h)-\frac{\gamma_0}{D_0^*}-\nu(h^*)
 \ge\left(z_0-\frac{\gamma_0}{(D_0^*)^2}\right)(D_0-D_0^*).
\end{equation*}
If $\gamma_0\in[0,\gamma_{\rm sat}(N)]$, then $z_0=\tfrac{\gamma_0}{(D_0^*)^2}$ by~\eqref{eq:case-i}, proving~\eqref{eq:hh-compare}.
If $\gamma_0\in(\gamma_{\rm sat}(N),\infty)$, then $b=\tfrac32$ and $z_0(D_0^*)^2=\gamma_{\rm sat}(N)<\gamma_0$ by~\eqref{eq:hh-threshold}. By part~(ii),~\eqref{eq:pure-hh}, and~\eqref{eq:suffix}, we have
\begin{equation*}
 D_{i+1}\le D_{i+1}^*
 \ \Longrightarrow\ h_i\le\operatorname{cap}(D_{i+1})\le h_i^*
 \ \Longrightarrow\ D_i\le D_i^*.
\end{equation*}
Since $D_N=D_N^*=1$, backward induction gives $D_0\le D_0^*$. Hence $(z_0-\tfrac{\gamma_0}{(D_0^*)^2})(D_0-D_0^*)\ge0$, proving~\eqref{eq:hh-compare} also in this case.

\emph{(vi)} In Definition~\ref{def:schedule}(iii), $P>1$ and $\tfrac N{16P^\rho}\ge1$ by~\eqref{eq:P-def}. Since $\lfloor t\rfloor\ge\tfrac t2$ for $t\in[1,\infty)$,~\eqref{eq:case-iii} gives
\begin{equation*}
 \frac{N}{32P^\rho}\le s=\left\lfloor\frac{N}{16P^\rho}\right\rfloor\le\frac{N}{16P^\rho}.
\end{equation*}
For $j\in\{1,\ldots,s\}$, it holds that $1+(P-1)\tfrac{s-j+1}{s}\in[1,P]$. By~\eqref{eq:case-iii} and~\eqref{eq:tree-bounds} in Lemma~\ref{lem:tree}, each $A_j$ is primitive with $|A_j|+1\le8P^\rho$, so~\eqref{eq:linear-tail} implies
\begin{equation*}
 q=N-\sum_{j=1}^s(|A_j|+1)\ge N-8sP^\rho\ge\tfrac N2\ge s\ge1,
\end{equation*}
which proves~\eqref{eq:block-number}.

\emph{(i)} The three cases in Definition~\ref{def:schedule} are disjoint and exhaustive. We verify that each determines a unique schedule of length $N$.

In case~(i), part~(iv) gives a unique solution $b\in[0,\tfrac32)$ of~\eqref{eq:case-i}. For this $b$,~\eqref{eq:hh-rec} uniquely determines $h=h^*(b)$ of length $N$ by part~(ii).

In case~(ii),~\eqref{eq:chain-def}, part~(ii), and~\eqref{eq:pd-join} uniquely determine each $h^{(j)}$ in~\eqref{eq:chain-candidates}, with $|h^{(j)}|=|\Pi_j|+1+|T_{N-j}|=(j-1)+1+(N-j)=N$. Definition~\ref{def:schedule}(ii) selects the least $j$ for which~\eqref{eq:chain-test} fails, or $j=N$ if none fails. Thus $h=h^{(j)}$ is unique.

In case~(iii),~\eqref{eq:case-iii} and Lemma~\ref{lem:tree} determine $s$ and the primitive blocks $A_j$. By~\eqref{eq:block-number} and~\eqref{eq:case-iii}, $q\ge s\ge1$. The suffix $B$ in~\eqref{eq:linear-tail} satisfies~\eqref{eq:pure-hh} since $B_i\le1<\operatorname{cap}(D_{i+1}(B))$ by~\eqref{eq:cap}. Starting from $h=B$, the updates $h\gets\operatorname{ConPD}(A_j,h)$ for $j=s,\ldots,1$ uniquely determine $h$ by~\eqref{eq:pd-join}, with $|h|=q+\sum_{j=1}^s(|A_j|+1)=N$ by~\eqref{eq:linear-tail}. This proves part~(i).
\end{proof}

\section{Proof of Theorem~\ref{thm:exact}}\label{app:exact}

We fix $h\in\R_{\ge0}^N$ and write $D_i=D_i(h)$ as in~\eqref{eq:suffix}. With $\gamma_0$ and $\operatorname{cap}$ from~\eqref{eq:normal} and~\eqref{eq:cap}, let's set
\begin{equation}\label{eq:reflect-coeff}
 a_0=\gamma_0,\quad c_N=0,\quad
 a_{i+1}=h_i^2,\quad \text{and} \quad c_i=(h_i-\operatorname{cap}(D_{i+1}))_+
 \quad\forall i\in\{0,\ldots,N-1\}.
\end{equation}
The next lemma extends~\eqref{eq:huber} to every fixed dimension and strengthens it whenever $a_i c_i>0$ for some iteration $i$.

\begin{lemma}\label{lem:reflect}
Under Assumption~\ref{ass:oracle}, for every $d\in\mathbb N$, it always holds that
\begin{equation}\label{eq:reflect}
 \frac{2L}{\sigma^2}\D_{N,d}(h)-\sum_{i=0}^N\frac{a_i}{D_i}
 \ge\sum_{i:c_i\in(0,\infty)}a_i\left(\frac{(h_i-1)^2}{D_{i+1}}-\frac1{D_i}\right)
 \ge\sum_{i=0}^{N-1}\frac{a_i c_i}{D_{i+1}}.
\end{equation}
\end{lemma}
\begin{proof}
It suffices to prove~\eqref{eq:reflect} for $d=1$. For any scalar instance, let's take the objective $z\mapsto f(z_1)$, initial point $x_0e_1$, and oracle outputs $g_ke_1$ in $\R^d$, where $e_1$ is the first coordinate vector. Then~\eqref{eq:unbiasedness} still holds and~\eqref{eq:sgd} generates $x_ke_1$ with the same terminal error, so $\D_{N,d}(h)\ge\D_{N,1}(h)$ by~\eqref{eq:risk}.

We adapt the two-point noise in~\cite{bai2026accelerating} to a single scalar objective. Let $b_i=\tfrac{\sigma}{L}\sqrt{a_i}$ for $i\in\{0,\ldots,N\}$. By~\eqref{eq:normal} and~\eqref{eq:reflect-coeff}, $b_0=R$ and $b_i=\tfrac{h_{i-1}\sigma}{L}$ for $i\in\{1,\ldots,N\}$. With $H_\delta$ defined in~\eqref{eq:huber-function}, we set
\begin{equation*}
 F_i(x)=
 \begin{cases}
 LH_{\frac{b_i}{D_i}}(x),&\text{if }c_i=0,\\
 \tfrac L2 x^2,&\text{if }c_i>0\text{ and }x\ge0,\\
 LH_{\delta}(x),\quad \delta=\tfrac{b_i(h_i-1)}{D_{i+1}},
 &\text{if }c_i>0\text{ and }x<0.
 \end{cases}
\end{equation*}
Here, $c_i>0$ implies $h_i>\operatorname{cap}(D_{i+1})\ge\tfrac32$ by~\eqref{eq:reflect-coeff} and~\eqref{eq:cap}, so $\delta\ge0$. Each $F_i'$ is continuous and piecewise linear with slopes in $\{0,L\}$, and $F_i(0)=F_i'(0)=0$.

Let $y_i^{(i)}=b_i$ and $y_{k+1}^{(i)}=y_k^{(i)}-\tfrac{h_k}{L}F_i'(y_k^{(i)})$ for $k\in\{i,\ldots,N-1\}$. If $c_i>0$, then $F_i'(b_i)=Lb_i$ and $y_{i+1}^{(i)}=-b_i(h_i-1)$. Since $F_i'(x)=-L\delta$ for $x\le-\delta$, induction using~\eqref{eq:suffix} gives, for $k\in\{i+1,\ldots,N\}$,
\begin{equation*}
 y_k^{(i)}=-b_i(h_i-1)+\delta\sum_{j=i+1}^{k-1}h_j
 \le -b_i(h_i-1)+\delta\sum_{j=i+1}^{N-1} h_j=-\frac{b_i(h_i-1)+\delta}{2}\le-\delta.
\end{equation*}
Thus, $y_N^{(i)}=-\tfrac12(b_i(h_i-1)+\delta)$. If $c_i=0$, then $F_i=LH_{\frac{b_i}{D_i}}$ and $y_i^{(i)}=b_i\ge0$. Therefore,~\eqref{eq:huber-iterate} at $k=N$ and~\eqref{eq:suffix} result in
\begin{equation*}
 y_N^{(i)}=b_i-\frac{b_i}{D_i}\sum_{j=i}^{N-1}h_j
 =\frac12\left(b_i+\frac{b_i}{D_i}\right).
\end{equation*}
In both cases,~\eqref{eq:huber-function} and $L^2b_i^2=\sigma^2a_i$ lead to
\begin{equation}\label{eq:scalar-loss}
 \frac{2L}{\sigma^2}F_i(y_N^{(i)})=
 \begin{cases}
 \dfrac{a_i(h_i-1)^2}{D_{i+1}},&\text{if }c_i\in(0,\infty),\\
 \dfrac{a_i}{D_i},&\text{if }c_i=0.
 \end{cases}
\end{equation}
For $t\in(1,\infty)$, let's define $f_t$ by integrating twice from $f_t(0)=f_t'(0)=0$, with
\begin{equation*}
 f_t''(x)=
 \begin{cases}
 F_i''(t^{-i}x),&\text{if }|x|\in[t^{i-\frac12},t^{i+\frac12})\text{ for }i\in\{0,\ldots,N\},\\
 0,&\text{otherwise}
 \end{cases}
 \quad\text{a.e.}
\end{equation*}
Since $f_t''\in[0,L]$ almost everywhere, $f_t\in\mathcal F_{0,L}(\R)$ and $0$ minimizes $f_t$. For $K\in[1,\infty)$ and $t\in(K^2,\infty)$, $t^i|x|\in[t^{i-\frac12},t^{i+\frac12})$ whenever $|x|\in[t^{-\frac12},K]$. Therefore, we have
\begin{equation*}
 |f_t''(t^i x)-F_i''(x)|\le L\mathbf 1\{|x|<t^{-\frac12}\}
 \qquad\text{for a.e. }x\in[-K,K].
\end{equation*}
Since $f_t(0)=f_t'(0)=F_i(0)=F_i'(0)=0$, integration from $0$ to $x\in[-K,K]$ yields
\begin{equation}\label{eq:scale-limit}
 |t^{-i}f_t'(t^i x)-F_i'(x)|\le L t^{-\frac12} \qquad \text{and} \qquad
 |t^{-2i}f_t(t^i x)-F_i(x)|\le LK t^{-\frac12}.
\end{equation}
Let's take $x_0=R$, and for $i\in\{1,\ldots,N\}$, independently of $\mathcal H_{i-1}$, draw
\begin{equation*}
 g_{i-1}-f_t'(x_{i-1})=
 \begin{cases}
 -\sigma t^i,&\text{with probability }\tfrac1{1+t^{2i}},\\
 \sigma t^{-i},&\text{with probability }\tfrac{t^{2i}}{1+t^{2i}}.
 \end{cases}
\end{equation*}
Then~\eqref{eq:unbiasedness} holds because
\begin{equation*}
 \E_{i-1}[g_{i-1}-f_t'(x_{i-1})]=\sigma\frac{-t^i+t^{2i}t^{-i}}{1+t^{2i}}=0 \quad \text{and} \quad
 \E_{i-1}[(g_{i-1}-f_t'(x_{i-1}))^2]=\sigma^2\frac{t^{2i}+t^{2i}t^{-2i}}{1+t^{2i}}=\sigma^2.
\end{equation*}
For $i\in\{0,\ldots,N\}$, we define
\begin{equation*}
 E_i:=\bigcap_{j=1}^N
 \Bigl\{g_{j-1}-f_t'(x_{j-1})=
 \begin{cases}
 -\sigma t^j,&\text{if }j=i,\\
 \sigma t^{-j},&\text{if }j\ne i
 \end{cases}\Bigr\},
\end{equation*}
and by independence,
\begin{equation}\label{eq:event-probability}
 \lim_{t\to\infty}t^{2i}\mathbb P(E_i)
 =\lim_{t\to\infty}\mathbb P(E_0)
 =\lim_{t\to\infty}\prod_{j=1}^N\frac{t^{2j}}{1+t^{2j}}=1.
\end{equation}
On $E_0$, $x_0=b_0$. On $E_i$ for $i\in\{1,\ldots,N\}$, smoothness gives $|f_t'(x)|\le L|x|$, so by~\eqref{eq:sgd},
\begin{align*}
 &|x_{k+1}|\le(1+h_k)|x_k|+\frac{h_k\sigma}{L}
 \quad\forall k\in\{0,\ldots,i-2\},\qquad
 |x_{i-1}|\le\left(R+\frac{\sigma}{L}\right)\prod_{k=0}^{i-2}(1+h_k),\\
\text{and} \quad &\lim_{t\to\infty}t^{-i}x_i
 =b_i+\lim_{t\to\infty}t^{-i}\left(x_{i-1}-\frac{h_{i-1}}L f_t'(x_{i-1})\right)=b_i.
\end{align*}
Let's fix $i\in\{0,\ldots,N\}$ and suppose $\lim_{t\to\infty}t^{-i}x_k=y_k^{(i)}$ on $E_i$ for $k\in\{i,\ldots,N-1\}$. With $K>1+|y_k^{(i)}|$,~\eqref{eq:scale-limit} and $L$-smoothness of $F_i$ give, for all sufficiently large $t$,
\begin{equation*}
 |t^{-i}f_t'(x_k)-F_i'(y_k^{(i)})|
 \le Lt^{-\frac12}+L|t^{-i}x_k-y_k^{(i)}|.
\end{equation*}
Thus, $\lim_{t\to\infty}t^{-i}f_t'(x_k)=F_i'(y_k^{(i)})$. Since the scaled noise on $E_i$ is $\sigma t^{-i-k-1}$ at step $k$,~\eqref{eq:sgd} gives
\begin{equation*}
 \lim_{t\to\infty}t^{-i}x_{k+1}
 =y_k^{(i)}-\frac{h_k}{L}F_i'(y_k^{(i)})=y_{k+1}^{(i)}.
\end{equation*}
Hence, $\lim_{t\to\infty}t^{-i}x_N=y_N^{(i)}$ on $E_i$ by induction. Each $E_i$ determines a single trajectory, so~\eqref{eq:scale-limit} and continuity of $F_i$ imply that
\begin{equation}\label{eq:event-loss}
 \lim_{t\to\infty}\E[t^{-2i}f_t(x_N)\mid E_i]=F_i(y_N^{(i)}).
\end{equation}
Since the events $E_i$ are disjoint and $f_t\ge0$,~\eqref{eq:risk} results in, for every $t\in(1,\infty)$,
\begin{equation*}
 \D_{N,1}(h)\ge\E[f_t(x_N)]\ge
 \sum_{i=0}^N\mathbb P(E_i)\E[f_t(x_N)\mid E_i].
\end{equation*}
Taking the limit of the finite sum using~\eqref{eq:event-probability} and~\eqref{eq:event-loss} yields
\begin{equation*}
 \D_{N,1}(h)\ge\lim_{t\to\infty}
 \sum_{i=0}^N t^{2i}\mathbb P(E_i)\E[t^{-2i}f_t(x_N)\mid E_i]
 =\sum_{i=0}^N F_i(y_N^{(i)}),
\end{equation*}
which proves the first inequality in~\eqref{eq:reflect} by~\eqref{eq:scalar-loss}. For $c_i>0$,~\eqref{eq:cap},~\eqref{eq:cap-algebra}, and~\eqref{eq:suffix} lead to
\begin{equation*}
 (h_i-1)^2
 =(\operatorname{cap}(D_{i+1})-1)^2+2(\operatorname{cap}(D_{i+1})-1)c_i+c_i^2
 \ge\frac{D_{i+1}}{D_{i+1}+2\operatorname{cap}(D_{i+1})}+c_i
 \ge\frac{D_{i+1}}{D_i}+c_i,
\end{equation*}
implying the second inequality in~\eqref{eq:reflect} by the multiplication by $\tfrac{a_i}{D_{i+1}}$ and the summation over $i$ with $c_i>0$.
\end{proof}

Now we are ready to prove Theorem~\ref{thm:exact}.
\begin{proof}[Proof of Theorem~\ref{thm:exact}]
Let's first fix $(d,\gamma_0)\in\mathbb N\times[0,\tfrac{29N}{7}]$. By~\eqref{eq:P-def} and Lemma~\ref{lem:hh-rec}(ii), we have
\begin{equation*}
 P^{1-\rho}\le\left(\frac{29}{7}\right)^{\frac{1-\rho}{2-\rho}}<2 \qquad \text{and} \qquad
 \gamma_0\le\frac{29N}{7}<12(N+1)\le\gamma_{\rm sat}(N).
\end{equation*}
So Definition~\ref{def:schedule} selects case~(i), giving $h^*=h^*(b)$ with $b$ determined by~\eqref{eq:case-i}. We write $D_i^*=D_i(h^*)$. Because $h^*$ satisfies~\eqref{eq:pure-hh}, all $c_i$ in~\eqref{eq:reflect-coeff} vanish for $h^*$. By~\eqref{eq:hh} and~\eqref{eq:normal}, the upper bound in~\eqref{eq:hh-risk} over the instances of dimension $d$ in~\eqref{eq:risk} therefore matches the lower bound in~\eqref{eq:reflect}, giving
\begin{equation}\label{eq:fixed-hh}
 \frac{2L}{\sigma^2}\D_{N,d}(h^*)
 =\frac{\gamma_0}{D_0^*}+\nu(h^*)
 =\frac{\gamma_0}{D_0^*}+\sum_{i=0}^{N-1}\frac{(h_i^*)^2}{D_{i+1}^*}.
\end{equation}
Now we fix any $h\in\R_{\ge0}^N\setminus\{h^*\}$. With $D_i=D_i(h)$ from~\eqref{eq:suffix} and $a_i,c_i$ from~\eqref{eq:reflect-coeff},~\eqref{eq:reflect} in Lemma~\ref{lem:reflect} gives
\begin{equation}\label{eq:fixed-competitor}
 \frac{2L}{\sigma^2}\D_{N,d}(h)
 \ge\frac{\gamma_0}{D_0}
 +\sum_{i=0}^{N-1}\frac{h_i^2}{D_{i+1}}
 +\sum_{i=0}^{N-1}\frac{a_i c_i}{D_{i+1}}.
\end{equation}
By~\eqref{eq:fixed-hh} and~\eqref{eq:fixed-competitor}, to prove $\D_{N,d}(h)>\D_{N,d}(h^*)$, it remains to show that
\begin{equation}\label{eq:strict-comparison}
 \frac{\gamma_0}{D_0}
 +\sum_{i=0}^{N-1}\frac{h_i^2}{D_{i+1}}
 +\sum_{i=0}^{N-1}\frac{a_i c_i}{D_{i+1}}
 >\frac{\gamma_0}{D_0^*}
 +\sum_{i=0}^{N-1}\frac{(h_i^*)^2}{D_{i+1}^*}.
\end{equation}
To prove~\eqref{eq:strict-comparison}, we apply~\eqref{eq:hh-support} with $(r_i,\mu_i,w_i)$ from~\eqref{eq:hh-coeff} and $z_i=z_i(b)$ from Definition~\ref{def:hh-chain}. By Lemma~\ref{lem:hh-rec}(iv), $h_{N-1}^*=b\in[0,\tfrac32)$. Since $\operatorname{cap}(1)=\tfrac32$ by~\eqref{eq:cap}, the last step is free in the sense of Definition~\ref{def:hh}. Let $p$ index the first free step. By Lemma~\ref{lem:hh-rec}(ii), precisely the first $p$ steps are capped, and we set
\begin{equation}\label{eq:remainder}
 E:=\sqrt{\frac{\gamma_0}{D_p^*}\left(\frac{D_0}{D_0^*}-1\right)^2
                 +\frac1{D_p^*}\sum_{i=0}^{N-1}w_i^2}>0.
\end{equation}
Since $h\ne h^*$,~\eqref{eq:hh-backward} implies $\sum_{i=0}^{N-1}w_i^2>0$, resulting in $E>0$. It follows~\eqref{eq:case-i} that
\begin{equation*}
 \frac{\gamma_0}{D_0}-\frac{\gamma_0}{D_0^*}+z_0(D_0-D_0^*)
 =\frac{\gamma_0}{D_0}\left(\frac{D_0}{D_0^*}-1\right)^2.
\end{equation*}
By Lemma~\ref{lem:hh-rec}(iii), we know $\mu_i\ge0$ for all $i$, with $\mu_i=0$ for $i\in\{p,\ldots,N-1\}$. Because $h_i-\operatorname{cap}(D_{i+1})\le c_i$ by~\eqref{eq:reflect-coeff},~\eqref{eq:hh-support} implies
\begin{equation}\label{eq:comparison-global}
\begin{aligned}
 &D_0\left(\frac{\gamma_0}{D_0}+\sum_{i=0}^{N-1}\frac{h_i^2+a_i c_i}{D_{i+1}}
 -\frac{\gamma_0}{D_0^*}-\nu(h^*)\right)\\
 &\quad\ge\gamma_0\left(\frac{D_0}{D_0^*}-1\right)^2
 +\sum_{i=0}^{N-1}\frac{D_0(w_i^2+a_i c_i)}{D_{i+1}}
 -D_0\sum_{i=0}^{p-1}\mu_i c_i
 \ge D_p^*E^2-\sum_{i=0}^{p-1}(D_0\mu_i-a_i)c_i,
\end{aligned}
\end{equation}
where the last inequality uses~\eqref{eq:remainder}, $a_i c_i\ge0$, and $D_0\ge D_{i+1}$ by~\eqref{eq:suffix}. If $p=0$, then $D_p^*E^2>0$ proves~\eqref{eq:strict-comparison} by~\eqref{eq:comparison-global} and~\eqref{eq:fixed-hh}. It therefore remains to consider the case
$p\in\{1,\ldots,N-1\}$ and prove that $\sum_{i=0}^{p-1}(D_0\mu_i-a_i)c_i<D_p^*E^2$.

\paragraph{Bounding $p$}
Since step $p$ is free, $\mu_p=0$ by Lemma~\ref{lem:hh-rec}(iii), and $z_p=r_p$ by~\eqref{eq:hh-coeff}. By~\eqref{eq:case-i} and~\eqref{eq:cap-growth} for $i\in\{0,\ldots,p-1\}$, we have that
\begin{equation}\label{eq:capped-growth}
 \gamma_0=z_0(D_0^*)^2\ge r_p(D_p^*)^2+12p>2D_p^*+1+12p.
\end{equation}
By setting $r_N=r_{N-1}+r_{N-1}^2$, from $\mu_i=0$ for $i\in\{p,\ldots,N-1\}$,~\eqref{eq:hh-coeff},~\eqref{eq:cap-mult}, and~\eqref{eq:suffix} imply that
\begin{equation}\label{eq:free-rec}
 r_{i+1}=r_i(1+r_i)\quad \text{and} \quad D_i^*=(1+2r_i)D_{i+1}^*
 \quad\forall i\in\{p,\ldots,N-1\}.
\end{equation}
Here, $r_p>0$ by~\eqref{eq:capped-growth}. For $r\in[0,\infty)$, we also have
\begin{equation*}
 \frac{d}{dr}\left(\log(1+2r)-\frac{2r}{1+r}\right)
 =\frac{2r^2}{(1+2r)(1+r)^2}\ge0\quad \text{and} \quad
 (1+2r)(1+r+r^2)-(1+r)^3=r^3.
\end{equation*}
Since $\log 1=0$ and $D_N^*=1$,~\eqref{eq:free-rec} gives
\begin{align*}
 N-p&=\frac1{r_p}-\frac1{r_N}+\sum_{i=p}^{N-1}\frac{r_i}{1+r_i}
 \le\frac1{r_p}-\frac1{r_N}+\frac12\log D_p^*,\\
 \text{and} \quad \frac{1}{r_p^2D_p^*}
 &=\frac1{r_N^2}\prod_{i=p}^{N-1}\frac{(1+r_i)^2}{1+2r_i}
 \le\frac1{r_N^2}\prod_{i=p}^{N-1}\frac{1+r_{i+1}}{1+r_i}
 =\frac{1+r_N}{r_N^2(1+r_p)}
 \le\left(\frac1{r_N}+\frac12\right)^2.
\end{align*}
Therefore, $\tfrac1{r_N}\ge\tfrac1{r_p\sqrt{D_p^*}}-\tfrac12$ and $\tfrac1{r_p}\le\tfrac{D_p^*}{2}$ by~\eqref{eq:capped-growth}, leading to
\begin{equation*}
 N-p\le\frac{1-\tfrac1{\sqrt{D_p^*}}}{r_p}+\frac{1+\log D_p^*}{2}
 \le\frac{D_p^*}2+\frac{1+\log D_p^*-\sqrt{D_p^*}}{2}<\frac{D_p^*}2+\frac15.
\end{equation*}
Since $\tfrac{d}{du}(\log u-\sqrt u)=\tfrac{2-\sqrt u}{2u}$, we have $\max_{u\in[1,\infty)}(\log u-\sqrt u)=\log4-2<-\tfrac35$. By~\eqref{eq:capped-growth} and $\gamma_0\in[0,\tfrac{29N}{7}]$,
\begin{equation}\label{eq:prefix-length}
 2D_p^*+1+12p\le\gamma_0\le\frac{29N}{7}
 <\frac{29}{7}\left(p+\frac{D_p^*}{2}+\frac15\right)
 \quad \text{and} \quad D_p^*>110p+\frac{12}{5}.
\end{equation}

\paragraph{Bounding the sum in~\eqref{eq:comparison-global}}
For $i\in\{0,\ldots,p-1\}$, step $i$ is capped. By~\eqref{eq:pure-hh}, Lemma~\ref{lem:hh-rec}(ii), and~\eqref{eq:suffix}, we have that
\begin{equation*}
 h_{i+1}^*\le\operatorname{cap}(D_{i+2}^*)\le h_i^*<2,\qquad
 D_{i+2}^*=D_{i+1}^*-2h_{i+1}^*>D_p^*-4.
\end{equation*}
It also follows~\eqref{eq:hh-coeff},~\eqref{eq:cap-mult}, and~\eqref{eq:cap-derivatives} that
\begin{align*}
 \mu_i-\mu_{i+1}
 &=2(r_{i+1}-r_i)-2r_i^2-2\mu_i\operatorname{cap}'(D_{i+1}^*)\\
 &\le2h_{i+1}^*\left(\frac1{D_{i+2}^*}-\frac1{D_{i+1}^*}\right)
 =\frac{4(h_{i+1}^*)^2}{D_{i+2}^*D_{i+1}^*}
 \le\frac{16}{D_p^*(D_p^*-4)}.
\end{align*}
Since $\mu_p=0$,~\eqref{eq:prefix-length} gives
\begin{equation}\label{eq:prefix-mu}
 0\le\mu_i=\sum_{j=i}^{p-1}(\mu_j-\mu_{j+1})
 \le\frac{16p}{D_p^*(D_p^*-4)}<\frac{0.2}{D_p^*}.
\end{equation}
By~\eqref{eq:suffix} and~\eqref{eq:hh-coeff}, we know
\begin{equation*}
 \frac{D_j}{D_j^*}
 =\frac{(1+2r_j)D_{j+1}+2w_j}{(1+2r_j)D_{j+1}^*}
 =\frac{D_{j+1}}{D_{j+1}^*}+\frac{2w_j}{D_j^*}.
\end{equation*}
For $i\in\{0,\ldots,p\}$, the Cauchy--Schwarz inequality,~\eqref{eq:remainder}, and~\eqref{eq:prefix-length} lead to
\begin{equation}\label{eq:prefix-ratio}
 \left|\frac{D_i}{D_i^*}-1\right|
 =\left|\frac{D_0}{D_0^*}-1-2\sum_{j=0}^{i-1}\frac{w_j}{D_j^*}\right|
 \le\left(\sqrt{\frac{D_p^*}{\gamma_0}}+2\sqrt{\frac{p}{D_p^*}}\right)E
 \le\left(\frac1{\sqrt2}+\frac2{\sqrt{110}}\right)E\le E.
\end{equation}
We know from~\eqref{eq:suffix} that $D_0^*=D_p^*+2\sum_{j=0}^{p-1}h_j^*\le D_p^*+4p$. For $i\in\{0,\ldots,p-1\}$, it holds from~\eqref{eq:hh-coeff} that $r_i=\tfrac{\operatorname{cap}(D_{i+1}^*)}{D_{i+1}^*}$. Thus,~\eqref{eq:prefix-length},~\eqref{eq:prefix-mu}--\eqref{eq:prefix-ratio}, and the monotonicity of $\operatorname{cap}(u)$ and $\tfrac{\operatorname{cap}(u)}u$ in Lemma~\ref{lem:hh-rec}(ii) imply that
\begin{equation}\label{eq:prefix-control}
\begin{aligned}
 D_0\mu_i&\le0.2(1+E)\left(1+\frac{4p}{D_p^*}\right)\le0.21(1+E),\\
 \text{and} \qquad c_i&\le |w_i|+\bigl(r_iD_{i+1}-\operatorname{cap}(D_{i+1})\bigr)_+
 \le |w_i|+h_i^*\left(\frac{D_{i+1}}{D_{i+1}^*}-1\right)_+\le |w_i|+2E.
\end{aligned}
\end{equation}
If $E\in[0.1,\infty)$, then $1+E\le11E$. By~\eqref{eq:prefix-control}, the Cauchy--Schwarz inequality,~\eqref{eq:remainder}, and~\eqref{eq:prefix-length}, we have
\begin{equation*}
 \sum_{i=0}^{p-1}(D_0\mu_i-a_i)c_i
 \le0.21(1+E)(\sqrt{pD_p^*}+2p)E
 \le0.21\cdot11\left(\frac1{\sqrt{110}}+\frac2{110}\right)D_p^*E^2
 <\tfrac12D_p^*E^2.
\end{equation*}
If $E\in(0,0.1)$, then~\eqref{eq:prefix-control} gives $D_0\mu_i<\tfrac14$. For each $i\in\{0,\ldots,p-1\}$ with $(D_0\mu_i-a_i)c_i>0$, we have $a_i<\tfrac14<a_0=\gamma_0$ by~\eqref{eq:capped-growth}. Hence, $i\in\{1,\ldots,p-1\}$ and $h_{i-1}=\sqrt{a_i}<\tfrac12$ by~\eqref{eq:reflect-coeff}. Since step $i-1$ is capped,~\eqref{eq:hh-coeff},~\eqref{eq:prefix-ratio}, and~\eqref{eq:cap} further yield
\begin{equation*}
 |w_{i-1}|\ge\operatorname{cap}(D_i^*)\frac{D_i}{D_i^*}-h_{i-1}
 >\tfrac32\cdot0.9-\tfrac12>\tfrac34.
\end{equation*}
By~\eqref{eq:prefix-control} and $|w_i|-w_i^2=\tfrac14-(|w_i|-\tfrac12)^2$, we know that
\begin{equation*}
 D_0\mu_i c_i\le\tfrac14(|w_i|+0.2)
 \le\tfrac14(w_i^2+\tfrac14+0.2)\le\tfrac14(w_i^2+w_{i-1}^2).
\end{equation*}
Thus, it follows~\eqref{eq:remainder} that
\begin{equation*}
 \sum_{i=0}^{p-1}(D_0\mu_i-a_i)c_i
 \le\frac14\sum_{i=1}^{p-1}(w_i^2+w_{i-1}^2)
 \le\frac12\sum_{i=0}^{N-1}w_i^2\le\tfrac12 D_p^*E^2.
\end{equation*}
In both cases, we always have
\begin{equation*}
 D_p^*E^2-\sum_{i=0}^{p-1}(D_0\mu_i-a_i)c_i
 \ge\tfrac12 D_p^*E^2>0.
\end{equation*}
From $D_0>0$,~\eqref{eq:comparison-global} and~\eqref{eq:fixed-hh} now lead to~\eqref{eq:strict-comparison}. Therefore, $\D_{N,d}(h)>\D_{N,d}(h^*)$ for every $h\ne h^*$, as a result of~\eqref{eq:fixed-competitor} and~\eqref{eq:fixed-hh}.
\end{proof}
\end{document}